\documentclass[11pt]{amsart}
\usepackage[english]{babel}
\usepackage{amsmath,amssymb,amsthm}
\usepackage[a4paper,left=2.1cm,right=2.1cm,top=2.71cm,bottom=2.71cm]{geometry}
\usepackage[hidelinks,
  linktocpage,pdfpagelabels,bookmarksnumbered,bookmarksopen]{hyperref}
\hypersetup{pdftitle={Openness of the Stable Bernstein Property for Anisotropic Integrands},
  pdfauthor={Chao Ji and Kai Sheng}}

\newtheorem{theorem}{Theorem}[section]
\newtheorem{lemma}[theorem]{Lemma}
\newtheorem{proposition}[theorem]{Proposition}
\theoremstyle{remark}
\newtheorem{remark}[theorem]{Remark}
\theoremstyle{plain}
\newtheorem{corollary}[theorem]{Corollary}
\newtheorem*{question}{Question}
\numberwithin{equation}{section}
\newcommand{\R}{\mathbb R}
\newcommand{\Sphere}{S}
\newcommand{\I}{\mathcal I}
\newcommand{\B}{\mathcal B}
\DeclareMathOperator{\diam}{diam}

\title[Openness of the stable Bernstein property]
  {Openness of the Stable Bernstein Property\\ for Anisotropic Integrands}
\author[C. Ji]{Chao Ji}

\address[C. Ji]{\newline\indent
	School of Mathematics
	\newline\indent
	East China University of Science and Technology
	\newline\indent
	Shanghai 200237, PR China }
\email{\href{mailto:jichao@ecust.edu.cn}{jichao@ecust.edu.cn}}

\author[K. Sheng]{Kai Sheng}

\address[K. Sheng]{\newline\indent
	School of Mathematics
	\newline\indent
	East China University of Science and Technology
	\newline\indent
	Shanghai 200237, PR China}

\email{\href{mailto:shengkai2001@outlook.com}{shengkai2001@outlook.com}}

\date{}

\begin{document}
\emergencystretch=4em
\flushbottom

\begin{abstract}
In this paper, we give an affirmative answer to an open problem of Mooney and Yang
concerning the flatness of stable critical points in $\R^4$
under small $C^2$ perturbations of the area integrand.
More generally, for every $n\geq2$, we prove that the stable
Bernstein property is open in the $C^2(\Sphere^n)$ topology
within the class of smooth uniformly elliptic integrands.
Specifically, this property
is equivalent to a scale-invariant local
H\"older estimate for the Gauss maps of stable immersions,
which holds uniformly under small $C^2$
perturbations of the integrand.
The proof of this estimate combines the
De Giorgi--Nash theorem with a blow-up argument based on the
oscillation of the Gauss map on intrinsic balls.
As an application, we prove that, for $2\leq n\leq6$, if $\Phi$
is a smooth uniformly elliptic integrand with
$\|\Phi-1\|_{C^2(\Sphere^n)}$ sufficiently small, then the image
of every complete, connected, two-sided $\Phi$-stable immersion
$F:M^n\to\R^{n+1}$ without boundary is an affine hyperplane.
No volume growth assumption is required, and the upper dimension
bound is sharp even for the area integrand.
\end{abstract}

\maketitle

\section{Introduction}

In this paper, we give an affirmative answer to a question of
Mooney and Yang~\cite{MYB} concerning the flatness of
stable critical points of the anisotropic area functional
\begin{equation}\label{functional}
  A_\Phi(F;U)=\int_U\Phi(\nu)\,d\mu_F,
\end{equation}
where $F:M^n\to\R^{n+1}$, $n\geq2$, is a smooth two-sided immersion
with a chosen global unit normal $\nu$, $d\mu_F$ is the induced
volume measure and $U\Subset M^\circ$ is open.

In \eqref{functional}, the integrand
\[
  \Phi:\R^{n+1}\setminus\{0\}\longrightarrow(0,\infty)
\]
is assumed to be smooth, positively one-homogeneous and uniformly
elliptic (see \cite{MYB}). Here positive one-homogeneity means that
\[
 \Phi(ty)=t\Phi(y),\qquad t>0,\quad y\in\R^{n+1}\setminus\{0\}.
\]
We denote by $\I_n$ the class of all such integrands.
Following Chodosh and Li~\cite{CLA}, we say that $F$ is $\Phi$-stable if
the first variation of \eqref{functional} is zero and the second
variation is nonnegative for every open $U\Subset M^\circ$ and
every smooth variation of $F$ compactly supported in $U$.
For stable critical points of \eqref{functional}, the question raised
by Mooney and Yang~\cite{MYB} can now be formulated as follows.

\begin{question}
Does there exist $\varepsilon>0$ such that, if $\Phi\in\I_3$ and
\[
  \|\Phi-1\|_{C^2(\Sphere^3)}<\varepsilon,
\]
then the image of every complete, connected, two-sided $\Phi$-stable
immersion $F:M^3\to\R^4$ without boundary is an affine hyperplane?
\end{question}

This question arises from the classical Bernstein problem, which
is to determine the values of $n$ for which every entire minimal
graph over $\R^n$ is an affine hyperplane.
Since every entire minimal graph is complete, two-sided and stable
(see \cite[proof of Theorem~6.2.2]{Simons}), it is natural to ask
whether the same conclusion holds for every complete, connected,
two-sided stable minimal immersion in $\R^{n+1}$ without boundary.
This is the stable Bernstein problem, which Chodosh and Li
\cite[Theorem~1.1]{CL} settled in the affirmative in $\R^4$ for
the area integrand $\Phi_{\rm E}(z)=|z|$.
In view of this result, Mooney~and~Yang~\cite{MYB} asked whether
flatness persists under small $C^2$ perturbations of $\Phi_{\rm E}$.
For further results on the stable Bernstein problem and its
anisotropic counterpart, we refer to \cite{CLA,CLMS,CP,FCS,HLW,LX,Mazet}
and the references therein.

\begin{samepage}
More generally, one may ask whether the stable Bernstein property
of a given integrand persists under small $C^2$ perturbations.
For $n\geq2$, an integrand $\Phi\in\I_n$ is said to have this
property if the image of every complete, connected, two-sided
$\Phi$-stable immersion $F:M^n\to\R^{n+1}$ without boundary is an
affine hyperplane. To formulate this question in terms of openness,
we denote by $\B_n$ the set of all such integrands and endow
$\I_n$ with the metric
\[
  d_2(\Phi,\Psi)=\|\Phi-\Psi\|_{C^2(\Sphere^n)},
  \qquad \Phi,\Psi\in\I_n,
\]
where the $C^2$ norm is taken with respect to the round metric on
$\Sphere^n$. Since $\Phi_{\rm E}=1$ on $\Sphere^3$, the question
of Mooney and Yang amounts to asking whether $\Phi_{\rm E}$ is an
interior point of $\B_3$ in $(\I_3,d_2)$. In this paper, we
establish a more general result by proving that $\B_n$ is open
in $(\I_n,d_2)$ for every $n\geq2$.\par
\end{samepage}

The stable Bernstein problem is also closely related to local
estimates for the Gauss map. Indeed, the image of a complete,
connected, two-sided immersion without boundary is an affine
hyperplane if and only if its Gauss map is constant.
To see how the variation of the unit normal on an intrinsic ball
can be controlled by stability, we first consider the area functional.
For a compact two-sided stable minimal immersion $F:M^3\to\R^4$
with nonempty boundary, Chodosh and Li \cite[Theorem~1.2]{CL}
proved that
\[
  |A_M(x)|\,d_M(x,\partial M)\leq C,\qquad x\in M^\circ,
\]
where $A_M$ is the second fundamental form, $d_M$ is the intrinsic
distance on $M$ and $C>0$ is a universal constant.
Let $B_M(p,R)\Subset M^\circ$ and $0<s<R$. Since
\[
  d_M(x,\partial M)\geq R-s,\qquad x\in B_M(p,s),
\]
we have
\[
  \sup_{B_M(p,s)}|d\nu|=\sup_{B_M(p,s)}|A_M|\leq\frac{C}{R-s}.
\]
Integrating along minimizing geodesics from $p$, we obtain
\[
  \diam\nu(B_M(p,s))\leq\frac{2Cs}{R-s},\qquad 0<s<R,
\]
where the diameter is taken with respect to the Euclidean distance.
If $\diam\nu(B_M(p,s))\leq \tfrac{2Cs}{R-s}$ holds on every intrinsic
ball of a complete, connected, two-sided immersion without boundary,
then letting $R\rightarrow\infty$ with $s>0$ fixed gives
\[
  \diam\nu(B_M(p,s))=0,
\]
and hence the Gauss map is constant.
For further results on curvature estimates for stable minimal
hypersurfaces and their anisotropic counterparts, we refer to
\cite{CLMS,HLW,Mazet,Schoen,SSY,Winklmann} and the references therein.
Thus, the study of the openness of $\B_n$ in $(\I_n,d_2)$ is
naturally connected to local estimates for the Gauss maps of
$\Phi$-stable immersions which hold uniformly for $\Phi$ in a
$C^2(\Sphere^n)$ neighborhood of a given $\Phi_0\in\B_n$.

\subsection{Literature review}

We first recall the classical Bernstein theorem for the minimal
surface equation
\[
  \operatorname{div}\left(\frac{Du}{\sqrt{1+|Du|^2}}\right)=0
  \quad\text{in }\R^n.
\]
For $n=2$, Bernstein \cite{Bernstein} proved that every entire
solution is affine. In his geometric proof of this theorem,
Fleming \cite{Fleming} related the Bernstein problem to the interior
regularity of area-minimizing hypersurfaces.
By refining Fleming's argument, De Giorgi \cite{DG} proved the
result for $n=3$. Subsequently, Almgren \cite{Almgren} treated
the case $n=4$ by establishing interior regularity for
area-minimizing hypersurfaces, and Simons \cite[Theorem~6.2.2]{Simons}
proved that every entire solution is affine for $n\leq7$. The restriction $n\leq7$ is sharp since Bombieri,
De Giorgi and Giusti \cite{BDG} constructed a nonaffine entire
solution in $\R^8$. For related results on the classical Bernstein
problem, see \cite{EH,Mooney} and the references~therein.

\begin{samepage}
Since every entire minimal graph is stable and has Euclidean volume
growth, a natural question is whether these two properties suffice to
ensure the flatness of a complete, connected, two-sided minimal
immersion without boundary. For $2\leq n\leq5$, Schoen, Simon and
Yau \cite[Theorem~3]{SSY} obtained curvature estimates which imply
that a complete, connected, two-sided stable minimal immersion
$F:M^n\to\R^{n+1}$ without boundary is flat if
\[
  \mu_F(B_M(p,R))\leq KR^n,\qquad R>0,
\]
for some $p\in M$ and a constant $K>0$ independent of $R$.
\end{samepage}
Schoen and Simon \cite{SS} established the corresponding result
for properly embedded hypersurfaces when $n=6$ under the stronger
assumption of Euclidean volume growth in extrinsic balls, namely,
\[
  \mu_F\bigl(\{x\in M:|F(x)-F(p)|<R\}\bigr)\leq KR^6,\qquad R>0.
\]
By means of a De Giorgi iteration argument, Bellettini
\cite[Theorem~1 and Remark~1.2]{Bel}
subsequently extended their result to complete immersions.

The next question is whether the volume growth assumption can be
removed. For $n=2$, do~Carmo and Peng \cite[Theorem~1.2]{CP} and
Fischer-Colbrie and Schoen \cite[Corollary~4]{FCS} independently
gave an affirmative answer, while Pogorelov \cite{Pog} obtained
the same conclusion for simply connected surfaces.
In higher dimensions, one possible approach is to derive Euclidean
volume growth from stability and then apply \cite[Theorem~3]{SSY}.
For $n=3$, Chodosh and Li \cite[Theorem~1.1]{CL} first proved
flatness by studying the level sets of a Green function.
In \cite{CLA}, they gave another proof based on intrinsic cubic
volume growth. More precisely, by combining the Gulliver--Lawson
conformal change with the $\mu$-bubble method, they proved that,
for every complete, two-sided, simply connected stable minimal
immersion $F:M^3\to\R^4$ without boundary,
\[
  \mu_F(B_M(p,R))\leq CR^3,\qquad p\in M,\quad R>0,
\]
where $C>0$ is a universal constant. The flatness of $F$ then
follows from \cite[Theorem~3]{SSY}.
To extend this approach to higher dimensions, a key step is to
estimate the volume of the $\mu$-bubbles.
For $n=4$, Chodosh, Li, Minter and Stryker \cite[Theorem~1.1]{CLMS}
proved flatness in $\R^5$ by establishing a spectral volume comparison
theorem in dimension three and thereby obtaining intrinsic Euclidean
volume growth. By applying the higher-dimensional spectral volume
comparison theorem of Antonelli and Xu \cite[Theorem~1]{AX},
Mazet \cite[Theorem~1.1]{Mazet} subsequently extended the result
to $\R^6$. However, even if Euclidean volume growth in intrinsic
balls is established for $n=6$, \cite[Theorem~3]{SSY} no longer
applies. Recently, Hong, Li and Wang \cite[Theorem~1.1]{HLW}
settled this remaining case by establishing a weighted curvature
estimate. Thus,
\[
  \Phi_{\rm E}\in\B_n,\qquad 2\leq n\leq6.
\]
See also \cite{CMR,HW,Mooney} and the references therein for
further results on the stable Bernstein problem.

In view of these results for the area functional, one may ask to what
extent they remain valid for general uniformly elliptic integrands.
For entire anisotropic minimal graphs, Jenkins \cite{Jenkins} proved
flatness for $n=2$, and Simon \cite{Simon} extended
this result to $n=3$. However, by constructing suitable subsolutions
and supersolutions to the anisotropic minimal surface equation,
Mooney and Yang \cite[Theorem~1.1]{MYB} obtained a nonaffine
entire solution in $\R^4$ for some $\Phi\in\I_4$.
For stable critical points of \eqref{functional}, flatness may fail
even when $n=3$. Indeed, for some $\Phi\in\I_3$, Mooney and Yang
\cite[Theorem~1.3 and Remark~1.4]{MYL} constructed a foliation of
each side of the Lawson cone
\[
  C_{11}=\{(x,y)\in\R^2\times\R^2:|x|=|y|\}
\]
by complete nonflat minimizers of $A_\Phi$. Since each leaf is
$\Phi$-stable, we have $\Phi\notin\B_3$.
For further results on the anisotropic Bernstein problem, we refer
to \cite{Mooney6,QWW,Yang} and the references therein.

Although the stable Bernstein property may fail for general
uniformly elliptic integrands, one may still ask whether it persists
under small perturbations of $\Phi_{\rm E}$.
For entire anisotropic minimal graphs, Simon \cite{Simon}
proved flatness for $n\leq7$ provided that
$\|\Phi-1\|_{C^3(\Sphere^n)}$ is sufficiently small.
With regard to stable critical points, Winklmann
\cite[Corollary~1.2]{Winklmann} obtained a Bernstein-type theorem
for $2\leq n\leq5$ under the assumptions that
$\|\Phi-1\|_{C^4(\Sphere^n)}$ is sufficiently small and
\[
  \mu_F(B_M(p,R_j))\leq KR_j^n,\qquad j\geq1,
\]
for some $p\in M$, a constant $K>0$ independent of $j$ and
a sequence $R_j\rightarrow\infty$ as $j\rightarrow\infty$.
To remove the volume growth assumption, Chodosh and Li
\cite[Theorem~1.4]{CLA} applied the $\mu$-bubble method to
establish intrinsic cubic volume growth for complete, two-sided,
simply connected $\Phi$-stable immersions in $\R^4$ under a
pinching condition on $D^2\Phi$. Since $\Phi$-stability is preserved
under passage to the universal cover (see \cite[footnote~3]{CLA}),
combining their result with
\cite[Corollary~1.2]{Winklmann}~gives
\[
  \Phi\in\B_3\quad\text{if }\|\Phi-1\|_{C^4(\Sphere^3)}
  \text{ is sufficiently small}
\]
(see \cite[Corollary~1.5]{CLA}). By adapting this approach to
higher dimensions, Li and Xia
\cite{LX}
subsequently obtained the corresponding results for $n=4,5$.

In both cases, $C^2$ closeness to area suffices to establish
Euclidean volume growth. Indeed, if $\|\Phi-1\|_{C^2(\Sphere^n)}$
is sufficiently small, then the pinching conditions in \cite{CLA,LX}
hold for $c\Phi$ with some $c>0$, and an immersion is $c\Phi$-stable
if and only if it is $\Phi$-stable.
The stronger assumption of $C^4$ closeness is needed in the
application of Winklmann's result \cite[Corollary~1.2]{Winklmann}.
This raises the question of whether the $C^4$ closeness assumption
can be weakened. In this direction, Chodosh and Li
\cite[Remark~1.6]{CLA} pointed out that $C^{2,\alpha}$ closeness
suffices for flatness in $\R^4$. However, smallness of
$\|\Phi-1\|_{C^2(\Sphere^3)}$ does not imply smallness of
$[D^2(\Phi-\Phi_{\rm E})]_{C^{0,\alpha}(\Sphere^3)}$ for any fixed
$\alpha\in(0,1)$.
For $n=2$, Lin~\cite{Lin} proved that $C^2$ closeness to area
suffices for the flatness of stable critical points (see \cite{CLA}).
In view of this result, Mooney~and~Yang~\cite{MYB} asked whether
the same conclusion holds for $n=3$ and raised the corresponding
question for entire anisotropic minimal graphs when $n\leq7$.
Recently, by exploiting the global variational structure of entire
graphs, Chen and Lan \cite[Theorem~1.1]{CLan} gave an affirmative
answer to the latter question. For related results on perturbations
of the area integrand, see \cite{DY,WinkInt,Winklmann} and the
references therein.

Motivated by \cite{CLan,MYB}, we study whether every $\Phi_0\in\B_n$
is an interior point of $\B_n$ in $(\I_n,d_2)$. More precisely, we
investigate whether the stable Bernstein property of $\Phi_0$
implies a local H\"older estimate for the Gauss maps of
$\Phi$-stable immersions, uniformly for $\Phi$ sufficiently close
to $\Phi_0$ in $C^2(\Sphere^n)$.

\subsection{Main results}

We first characterize the stable Bernstein property in terms of
a local H\"older estimate for the Gauss map that holds uniformly
under small $C^2$ perturbations of the integrand.

\begin{theorem}\samepage
For $n\geq2$ and $\Phi_0\in\I_n$, the following statements are equivalent.\label{main}
\begin{itemize}
\item[\textup{(i)}] $\Phi_0\in\B_n$.
\item[\textup{(ii)}] There exist $\varepsilon>0$, $C>0$ and $\beta\in(0,1)$,
depending only on $n$ and $\Phi_0$, such that if $\Phi\in\I_n$,
$d_2(\Phi,\Phi_0)<\varepsilon$ and $(F,\nu)$ is $\Phi$-stable in
$B_M(p,R)\Subset M^\circ$, then
\begin{equation}\label{decay}
  \diam\nu(B_M(p,s))\leq C\left(\frac{s}{R}\right)^\beta,
  \qquad 0<s\leq R.
\end{equation}
\item[\textup{(iii)}] $\Phi_0$ is an interior point of $\B_n$ in $(\I_n,d_2)$.
\end{itemize}
In particular, $\B_n$ is open in $(\I_n,d_2)$.
\end{theorem}

As an application of Theorem~\ref{main}, we obtain the following
result concerning the flatness of stable critical points of
\eqref{functional} under small $C^2$ perturbations of the area
integrand $\Phi_{\rm E}$.

\begin{corollary}\label{area}
For $2\leq n\leq6$, there exist $\varepsilon_n>0$, $C_n>0$ and
$\beta_n\in(0,1)$, depending only on $n$, such that if $\Phi\in\I_n$ and
\[
  \|\Phi-1\|_{C^2(\Sphere^n)}<\varepsilon_n,
\]
then $\Phi\in\B_n$ and \eqref{decay} holds with $C=C_n$ and $\beta=\beta_n$
whenever $(F,\nu)$ is $\Phi$-stable in $B_M(p,R)\Subset M^\circ$.
\end{corollary}

\begin{remark}
The upper bound $n\leq6$ in Corollary~\ref{area} is sharp even for
$\Phi=\Phi_{\rm E}$. Indeed, the Simons cone in $\R^8$ is
area-minimizing \cite{BDG} and its only singular point is the origin.
By the foliation theorem of Hardt and Simon \cite[Theorem~2.1]{HS},
there exists a smooth, complete, connected, two-sided area-minimizing
hypersurface $\Sigma$ asymptotic to this cone
(see also \cite[Remark~6.1]{MYB}). Thus $\Sigma$ is stable and nonflat,
and so is $\Sigma\times\R^{n-7}$ for $n>7$
(see \cite[proof of Corollary~1.2]{HLW}).
\end{remark}

\begin{samepage}
To the best of our knowledge, the openness of $\B_n$ in $(\I_n,d_2)$
has not been established for arbitrary $n\geq2$.
It is worth pointing out that Theorem~\ref{main} applies to
perturbations of any integrand $\Phi_0\in\B_n$, whereas the
perturbation results in \cite{CLA,LX,Lin,Winklmann} concern
the area integrand $\Phi_{\rm E}$. Moreover,
Corollary~\ref{area} can be regarded as an analogue of
\cite[Theorem~1.1]{CLan} for stable critical points of
\eqref{functional}. Under the same $C^2$ closeness assumption,
Chen and Lan proved flatness for entire anisotropic minimal graphs
when $1\leq n\leq7$, while Corollary~\ref{area} gives flatness
for stable critical points when $2\leq n\leq6$. In particular,
for $n=3$, we give an affirmative answer to the question of
Mooney and Yang~\cite{MYB}.\par
\end{samepage}

\subsection{Difficulties and ideas of the proof}

Our study of the stable Bernstein property for anisotropic integrands
focuses on the following two problems.
\begin{enumerate}
\item[\textup{(A)}] the local H\"older continuity of the Gauss maps
of $\Phi$-stable immersions, uniformly for $\Phi$ close to
$\Phi_0\in\B_n$ in $C^2(\Sphere^n)$, and
\item[\textup{(B)}] the openness of $\B_n$ in $(\I_n,d_2)$.
\end{enumerate}

With regard to (A), in view of the identity $|d\nu|=|A_M|$,
a natural approach is to establish an interior curvature estimate
by a blow-up argument (see, for instance, Chodosh and Li
\cite[Theorem~1.2]{CL} and De Rosa and Halavati
\cite[Proposition~9.2\textup{(i)}]{DRH}).
A key step in this argument is to show that the limit immersion
is nonflat. Indeed, the immersions are rescaled so that
$|A_{M_j}(0)|=1$, and the local $C^2$ convergence yields
$|A_M(0)|=1$. However, this argument cannot be applied directly
to our problem, since the local $C^1$ convergence of the graphs
under $C^2$ perturbations of $\Phi_0$ does not allow us to pass
to the limit in $|A_{M_j}(0)|=1$.

To overcome this difficulty, we adapt an idea of Chen and Lan~\cite{CLan},
who compared the unit normals at two points to rule out convergence
to a hyperplane.
As they pointed out, however, their argument relies on the global
graph structure and hence does not apply directly to stable critical
points of \eqref{functional} in $\R^4$. For an immersion, two points
with distinct unit normals may even have the same image.
We therefore use the intrinsic distance to choose the center and
the scale so that, after rescaling, the two points remain in a fixed
intrinsic ball and their unit normals stay a fixed positive distance apart.

A further difficulty is to construct a complete limit immersion from
the local graphical limits. Our choice of scale yields graphical
charts of uniform radius on expanding intrinsic balls. Without
assuming any volume growth bound, we obtain a uniform bound on the
number of charts needed to cover each fixed intrinsic ball. By using
the limiting intrinsic distances to glue the charts, we keep distinct
sheets separate at self-intersections and obtain a complete limit
immersion.

The main difficulty in proving the $\Phi_0$-stability of this
immersion lies in the fact that local $C^1$ convergence
does not ensure convergence of the second fundamental forms.
In order to overcome this difficulty, we express
the first and second variations in local coordinates, involving only
first derivatives of the immersions and the variation fields. The
$C^1$ convergence of the transition maps then allows us to pass to
the limit in the mixed terms of the second variation on overlapping
charts.

Now suppose that $\Phi$ is sufficiently close to $\Phi_0$ in $C^2(\Sphere^n)$
and that $F$ is $\Phi$-stable in $B_M(p,R)\Subset M^\circ$.
Since $\Phi_0\in\B_n$ rules out a complete nonflat $\Phi_0$-stable
limit, we obtain a local graph $h$ over the tangent plane at $p$
with $|Dh(u)|<1$ for $|u|<cR/4$, where $c\in(0,1)$ depends only
on $n$ and $\Phi_0$. The De Giorgi--Nash theorem
\cite[Theorem~3.17]{FR} applied to the first derivatives of $h$
then gives \eqref{decay}.

Concerning (B), for any complete, connected, two-sided $\Phi$-stable
immersion without boundary, letting $R\rightarrow\infty$ in
\eqref{decay} with $s>0$ fixed shows that the Gauss map is constant.
Thus, by completeness, $\Phi\in\B_n$ whenever
$d_2(\Phi,\Phi_0)<\varepsilon$. In particular, for $2\leq n\leq6$,
the stable Bernstein theorem \cite{CL,CLMS,FCS,HLW,Mazet} allows us
to take $\Phi_0=\Phi_{\rm E}$ in Theorem~\ref{main}, which gives
Corollary~\ref{area}.

The rest of the paper is organized as follows. In
Section~\ref{prelim}, we derive local estimates for $\Phi$-stationary
graphs, prove a local $C^1$ compactness result and express the first
and second variations of \eqref{functional} in local coordinates.
Section~\ref{compact} is devoted to the construction of the complete
nonflat $\Phi_0$-stable immersion.
Finally, in Sections~\ref{openness}
and~\ref{perturbations}, we prove Theorem~\ref{main} and
Corollary~\ref{area}, respectively.

Throughout the paper, we use the following conventions.
\begin{itemize}
\setlength{\itemsep}{3pt plus 2pt}
\item For $\Phi\in\I_n$, we fix constants
$0<\lambda_\Phi\leq\Lambda_\Phi<\infty$, depending only on $n$
and $\Phi$, such that
\[
  \lambda_\Phi I\leq D^2\Phi(\xi)|_{\xi^\perp}\leq\Lambda_\Phi I,
  \qquad \xi\in\Sphere^n.
\]
\item Since $\Phi$ need not be even, we fix a global unit normal
$\nu$ along $F$. For a smooth variation $F_t$ of $F$, we choose
$\nu_t$ continuously in $t$ with $\nu_0=\nu$.
Since $F$ need not be injective, there may exist $p,q\in M$ such
that $p\ne q$ and $F(p)=F(q)$. A variation field is defined on $M$
and may therefore take different values at $p$ and $q$.
\item For an open set $O\subset M^\circ$, we say that $(F,\nu)$ is
$\Phi$-stationary in $O$ if
$\left.\frac{d}{dt}A_\Phi(F_t;U)\right|_{t=0}=0$ for every open
$U\Subset O$ and every smooth variation $F_t$ of $F$ compactly
supported in $U$. If, in addition,
$\left.\frac{d^2}{dt^2}A_\Phi(F_t;U)\right|_{t=0}\geq0$ for the
same class of variations, we say that $(F,\nu)$ is $\Phi$-stable in
$O$. In the sequel, we use $F$ in place of $(F,\nu)$ whenever
the unit normal has been fixed.
\end{itemize}

\section{Preliminaries}\label{prelim}

In this section, we introduce some notation and prove several preliminary results.
Let $D_a(u)$ denote the open ball in $\R^n$ of radius $a>0$
centered at $u$ and set $D_a=D_a(0)$.
For $0<\beta<1$ and $U\subset\R^n$, the H\"older seminorm of $f$ on $U$ is given by
\[
  [f]_{C^{0,\beta}(U)}
  =\sup_{\substack{u,v\in U\\u\ne v}}\frac{|f(u)-f(v)|}{|u-v|^\beta}.
\]

\subsection{Graphs over tangent planes}

In this subsection, we reduce the study of the Gauss map on an intrinsic ball to that of the gradient of a function on a Euclidean ball. For this purpose, we shall represent $F$ locally as a graph over the tangent plane at $x$ and determine which intrinsic balls are contained in the image of the chart.

Since $\Phi$ need not be even, the value of \eqref{functional} may depend on the choice of the unit normal. To specify the orientation of a chart, let $P$ be an $(n+1)\times n$ matrix with columns $P_1,\ldots,P_n$ and set
\[
 W(P)=*(P_1\wedge\cdots\wedge P_n),
\]
where $*$ denotes the Hodge star with respect to the standard orientation of $\R^{n+1}$. By a chart we mean a diffeomorphism $\psi$ of an open set $V\subset\R^n$ onto an open subset of $M$. We orient $M$ by $\nu$ and call $\psi$ positive if, for $X=F\circ\psi$,
\[
 W(DX)=|W(DX)|\,\nu\circ\psi\quad\text{in }V.
\]

The following lemma gives a positive chart $\psi$ for which
$B_M(x,s)\subset\psi(D_s)$ whenever $0<s\leq a$.
In Section~\ref{compact}, we shall also use the comparison between
$d_M(\psi(u),\psi(v))$ and $|u-v|$ to estimate the number of charts
needed to cover an intrinsic ball.

\begin{lemma}\label{graph}
Let $B_M(x,3a)\Subset M^\circ$ and set $e=\nu(x)$. Choose a linear isometry $E:\R^n\to e^\perp$ with $W(E)=e$. Suppose that
\[
 |\nu(y)-e|<1/10,\qquad y\in B_M(x,3a).
\]
Then there exist a positive chart $\psi:D_a\to M$ with $\psi(0)=x$ and $h\in C^\infty(D_a)$ such that
\[
 F\circ\psi(u)=F(x)+Eu+h(u)e,\qquad
 h(0)=0,\quad Dh(0)=0,\quad |Dh|<1\quad\text{in }D_a.
\]
Moreover, for $u,v\in D_a$ and $0<s\leq a$,
\begin{equation}\label{distance}
  |u-v|\leq d_M(\psi(u),\psi(v))\leq 2|u-v|,\qquad
  B_M(x,s)\subset\psi(D_s).
\end{equation}
\end{lemma}

\begin{proof}
We first show that the orthogonal projection onto the tangent plane at $x$ is locally invertible along the immersion in $B_M(x,3a)$. In the coordinates given by $E$, let
\[
 \pi(y)=E^T(F(y)-F(x)),\qquad y\in B_M(x,3a).
\]
For $y,z\in B_M(x,3a)$, we have
\[
 |\pi(y)-\pi(z)|\leq |F(y)-F(z)|\leq d_M(y,z).
\]
Using $dF_y(v)\perp\nu(y)$ and $|dF_y(v)|=|v|$ for $v\in T_yM$,
we obtain
\[
  \begin{aligned}
    |d\pi_y(v)|^2
    &=|v|^2-\langle dF_y(v),e\rangle^2\\
    &=|v|^2-\langle dF_y(v),e-\langle e,\nu(y)\rangle\nu(y)\rangle^2\\
    &\geq |v|^2\big(1-|e-\langle e,\nu(y)\rangle\nu(y)|^2\big)
     =\langle e,\nu(y)\rangle^2|v|^2.
  \end{aligned}
\]
Since $\langle e,\nu(y)\rangle=1-|\nu(y)-e|^2/2>199/200$, $\pi$ is
a local diffeomorphism in $B_M(x,3a)$ and $\|(d\pi_y)^{-1}\|<2$.

To construct $\psi$ on all of $D_a$, we lift the segment
$t\mapsto tu$ under $\pi$ starting at $x$. For $u\in D_a$, let
$\gamma_u:[0,T_u)\to B_M(x,3a)$ be the maximal forward solution of
\begin{equation}\label{lift}
  \dot\gamma_u(t)=(d\pi_{\gamma_u(t)})^{-1}u,\qquad \gamma_u(0)=x.
\end{equation}
Integrating along $\gamma_u$ and using $\|(d\pi_y)^{-1}\|<2$,
we obtain, for $0\leq s<t<T_u$,
\[
  d_M(\gamma_u(s),\gamma_u(t))
  \leq\int_s^t|\dot\gamma_u(\sigma)|\,d\sigma\leq 2(t-s)|u|.
\]
If $T_u\leq1$, then
\[
  d_M(x,\gamma_u(t))\leq2t|u|<2a\quad\text{for }0\leq t<T_u,\qquad
  \lim_{s,t\rightarrow T_u^-}d_M(\gamma_u(s),\gamma_u(t))=0.
\]
By the compactness of $\overline{B_M(x,2a)}$, there exists
$y_u\in\overline{B_M(x,2a)}\subset B_M(x,3a)$ such that
$\gamma_u(t)\rightarrow y_u$ as $t\rightarrow T_u^-$.
Since $y\mapsto(d\pi_y)^{-1}u$ is smooth near $y_u$, the solution
of \eqref{lift} would extend beyond $T_u$, contrary to the maximality
of $T_u$.
Thus $T_u>1$ for every $u\in D_a$, and we may set
$\psi(u)=\gamma_u(1)$. Since $\gamma_0(t)=x$ and $\gamma_u(t)$
depends smoothly on $u$, $\psi(0)=x$ and $\psi$ is smooth.
By \eqref{lift} and $\pi(x)=0$,
\[
  \pi(\psi(u))=\int_0^1 d\pi_{\gamma_u(t)}(\dot\gamma_u(t))\,dt=u,
\]
which proves that $\psi$ is injective. Differentiating
$\pi(\psi(u))=u$ with respect to $u$, we obtain
\[
  d\pi_{\psi(u)}\circ d\psi_u=I,\qquad
  d\psi_u=(d\pi_{\psi(u)})^{-1},\qquad \|d\psi_u\|<2.
\]
By the inverse function theorem, $\psi$ is a diffeomorphism of
$D_a$ onto an open subset of $M$.

We next determine the unit normal of the graph in order to estimate
$|Dh|$. Let $X=F\circ\psi$ and $h(u)=\langle X(u)-F(x),e\rangle$.
Since $E^T(X(u)-F(x))=u$ and $X(0)=F(x)$, we have
\[
  X(u)-F(x)=EE^T(X(u)-F(x))+h(u)e=Eu+h(u)e,\qquad h(0)=0.
\]
Denoting by $E_i$ the $i$th column of $E$, we obtain
\[
  \begin{aligned}
    \langle e-EDh,\partial_iX\rangle
    &=\langle e-EDh,E_i+(\partial_i h)e\rangle
      =\partial_i h-\partial_i h=0,\\
    \langle W(DX),e\rangle
    &=\det(DX,e)=\det(E,e)=1=\langle e-EDh,e\rangle.
  \end{aligned}
\]
Since $(\operatorname{Im}DX(u))^\perp=\R\nu(\psi(u))$ and
$\langle\nu(\psi(u)),e\rangle>199/200$, it follows that
\begin{equation}\label{normal}
  W(DX)=e-EDh,\qquad
  \nu\circ\psi=\frac{e-EDh}{\sqrt{1+|Dh|^2}}.
\end{equation}
In particular, $\psi$ is positive, and \eqref{normal} together
with $\nu(\psi(0))=e$ gives
\[
  Dh(0)=0,\qquad |Dh|^2=\frac{1}{\langle\nu\circ\psi,e\rangle^2}-1
  <(200/199)^2-1<1.
\]

It remains to prove \eqref{distance}. For $u,v\in D_a$, integrating along
the segment from $u$ to $v$ and using $\|d\psi\|<2$, we obtain
\[
  |u-v|=|\pi(\psi(u))-\pi(\psi(v))|\leq d_M(\psi(u),\psi(v))
  \leq\int_0^1|d\psi_{u+t(v-u)}(v-u)|\,dt\leq 2|u-v|.
\]
Given $0<s\leq a$ and $y\in B_M(x,s)$, choose a piecewise smooth
curve $\gamma:[0,1]\to M$ joining $x$ to $y$ such that
$\int_0^1|\dot\gamma(t)|\,dt<s$. For every $t\in[0,1]$, we have
\[
  |\pi(\gamma(t))|\leq d_M(x,\gamma(t))
  \leq\int_0^t|\dot\gamma(\sigma)|\,d\sigma<s.
\]
By the continuity of $\gamma$ and the openness of $\psi(D_s)$,
$\gamma^{-1}(\psi(D_s))$ is open in $[0,1]$. Since
$\pi(\gamma(t))\in D_s$ for $t\in[0,1]$ and $\pi(\psi(u))=u$
for $u\in D_s$,
\[
  \gamma^{-1}(\psi(D_s))
  =\{t\in[0,1]:\gamma(t)=\psi(\pi(\gamma(t)))\}.
\]
Both $\gamma$ and $\psi\circ\pi\circ\gamma$ are continuous on $[0,1]$,
so $\gamma^{-1}(\psi(D_s))$ is also closed in $[0,1]$.
As $\gamma(0)=\psi(0)$, the connectedness of $[0,1]$ implies that
$\gamma^{-1}(\psi(D_s))=[0,1]$ and hence $y=\gamma(1)\in\psi(D_s)$,
which proves \eqref{distance}.
This completes the proof.
\end{proof}

\subsection{Uniform estimates and the limiting equation}

In this subsection, we derive a uniform H\"older estimate for $Dh$
and use it to pass to the limit in the equation satisfied by $h$.

For $e\in\Sphere^n$, let $E:\R^n\to e^\perp$ be a linear isometry with $W(E)=e$. Given $b\in\R^{n+1}$ and $h\in C^\infty(D_a)$, set
\[
 X(u)=b+Eu+h(u)e,\qquad \phi(p)=\Phi(e-Ep).
\]
We equip $X$ with the unit normal in \eqref{normal}.
For $e=e_{n+1}$ and $Ep=(p,0)$, this gives
$\phi(p)=\Phi(-p,1)$ as in \cite[(2)]{CLan}.

The following lemma shows that $\Phi$-stationarity is preserved
under the positive charts in Lemma~\ref{graph} and gives the
equation satisfied by $h$.

\begin{lemma}\label{chart}
Suppose that $(F,\nu)$ is $\Phi$-stationary in an open set $O\subset M^\circ$. If $\psi:D_a\to M$ is a positive chart with $\psi(D_a)\subset O$, then $F\circ\psi$ is $\Phi$-stationary in $D_a$. Moreover, every $\Phi$-stationary graph $X$ as above satisfies
\begin{equation}\label{graphfirst}
 \int_{D_a}D\phi(Dh)\cdot D\zeta\,du=0,\qquad \zeta\in C_c^\infty(D_a).
\end{equation}
\end{lemma}

\begin{proof}
We first prove the $\Phi$-stationarity of $F\circ\psi$.
Let $U\Subset D_a$ be open and let $X_t$ be a smooth variation
of $X=F\circ\psi$ supported in a compact set $K\subset U$.
We extend this variation to $M$ by setting
\[
  F_t(q)=
  \begin{cases}
    X_t(\psi^{-1}(q)),&q\in\psi(U),\\
    F(q),&q\in M\setminus\psi(U).
  \end{cases}
\]
Since $X_t=F\circ\psi$ on $D_a\setminus K$, $F_t$ is a smooth
variation of $F$ supported in $\psi(K)\subset\psi(U)\Subset O$.
As $\psi$ is positive and $F_t\circ\psi=X_t$ on $U$, we have,
for $t$ near $0$,
\[
  A_\Phi(F_t;\psi(U))=\int_U\Phi(W(DX_t))\,du=A_\Phi(X_t;U).
\]
Differentiating at $t=0$ and using the $\Phi$-stationarity of
$(F,\nu)$ in $O$ gives
\[
  \left.\frac{d}{dt}A_\Phi(X_t;U)\right|_{t=0}
  =\left.\frac{d}{dt}A_\Phi(F_t;\psi(U))\right|_{t=0}=0,
\]
which proves that $X$ is $\Phi$-stationary in $D_a$.

Suppose now that $X(u)=b+Eu+h(u)e$ is $\Phi$-stationary in $D_a$.
Let $\zeta\in C_c^\infty(D_a)$ and choose an open set $U\Subset D_a$
such that $\operatorname{supp}\zeta\subset U$. For the variation
$X_t=X+t\zeta e$, the equality $W(DX_t)=e-E(Dh+tD\zeta)$ gives
$\Phi(W(DX_t))=\phi(Dh+tD\zeta)$. It follows that
\[
  0=\left.\frac{d}{dt}A_\Phi(X_t;U)\right|_{t=0}
  =\left.\frac{d}{dt}\int_U\phi(Dh+tD\zeta)\,du\right|_{t=0}
  =\int_{D_a}D\phi(Dh)\cdot D\zeta\,du,
\]
which proves \eqref{graphfirst}.
This completes the proof.
\end{proof}

To apply the De Giorgi--Nash theorem to $\partial_i h$, we need
ellipticity bounds for $D^2\phi(p)$ that hold uniformly for $|p|\leq1$
and $\Phi$ close to $\Phi_0$ in $d_2$. Since
$1\leq|e-Ep|=\sqrt{1+|p|^2}\leq\sqrt2$ for $|p|\leq1$,
we first relate the derivatives of $\Phi-\Phi_0$ on an annulus
to those of its restriction to $\Sphere^n$.

\begin{lemma}\label{ellipticity}
Let $\Phi_0\in\I_n$. For $\Phi\in\I_n$, we have
\begin{equation}\label{annulus}
  \|\Phi-\Phi_0\|_{C^2(\{\rho\leq |z|\leq R\})}
  \leq C(n,\rho,R)d_2(\Phi,\Phi_0),\qquad 0<\rho<R,
\end{equation}
where $C(n,\rho,R)$ depends only on $n$, $\rho$ and $R$.
Moreover, there exists $\eta=\eta(n,\Phi_0)>0$ such that, if
$d_2(\Phi,\Phi_0)<\eta$, then, with $\lambda=\lambda_{\Phi_0}/2$
and $\Lambda=2\Lambda_{\Phi_0}$,
\begin{equation}\label{common}
  \lambda |w|^2\leq D^2\Phi(\xi)[w,w]\leq\Lambda |w|^2,
  \qquad \xi\in\Sphere^n,\quad w\in\xi^\perp.
\end{equation}
Under the same assumption on $d_2(\Phi,\Phi_0)$, for all $p,w\in\R^n$,
we also have
\begin{equation}\label{graphEll}
  \frac{\lambda |w|^2}{(1+|p|^2)^{3/2}}
  \leq D^2\phi(p)[w,w]\leq\frac{\Lambda |w|^2}{\sqrt{1+|p|^2}}.
\end{equation}
\end{lemma}

\begin{proof}
Given $\Phi\in\I_n$, $z\ne0$ and $w\in\R^{n+1}$, set
$g=(\Phi-\Phi_0)|_{\Sphere^n}$, $\xi=z/|z|$ and
$w^\top=w-\langle w,\xi\rangle\xi$.~Since
\[
  \left.\frac{d}{dt}|z+tw|\right|_{t=0}=\langle w,\xi\rangle,\qquad
  \left.\frac{d}{dt}\frac{z+tw}{|z+tw|}\right|_{t=0}=\frac{w^\top}{|z|},
\]
differentiating $(\Phi-\Phi_0)(z)=|z|g(\xi)$ gives
\[
  D(\Phi-\Phi_0)(z)=g(\xi)\xi+\nabla_{\Sphere^n}g(\xi).
\]
Let $\tau\in T_\xi\Sphere^n$ and denote by $\nabla^{\Sphere^n}$
the Levi-Civita connection on $\Sphere^n$. Differentiating
$\langle\nabla_{\Sphere^n}g(\xi),\xi\rangle=0$ in the direction
$\tau$ and decomposing $D_\tau(\nabla_{\Sphere^n}g)$ into its
tangential and normal components, we obtain
\[
  \begin{aligned}
    D_\tau(\nabla_{\Sphere^n}g)
    &=\nabla^{\Sphere^n}_\tau\nabla_{\Sphere^n}g
      -\langle\nabla_{\Sphere^n}g(\xi),\tau\rangle\xi,\\
    D_\tau\big(g(\xi)\xi+\nabla_{\Sphere^n}g(\xi)\big)
    &=\langle\nabla_{\Sphere^n}g(\xi),\tau\rangle\xi+g(\xi)\tau
      +D_\tau(\nabla_{\Sphere^n}g)\\
    &=g(\xi)\tau+\nabla^{\Sphere^n}_\tau\nabla_{\Sphere^n}g.
  \end{aligned}
\]
Substituting $\tau=w^\top/|z|$ and taking the scalar product with $w$ gives
\[
  D^2(\Phi-\Phi_0)(z)[w,w]
  =\frac{\nabla^2_{\Sphere^n}g(\xi)[w^\top,w^\top]+g(\xi)|w^\top|^2}{|z|}.
\]
Since $|w^\top|\leq|w|$ and $\|g\|_{C^2(\Sphere^n)}=d_2(\Phi,\Phi_0)$,
we obtain \eqref{annulus}.

With $C(n,1/2,2)$ as in \eqref{annulus}, choose $\eta=\eta(n,\Phi_0)>0$
such that $C(n,1/2,2)\eta\leq\lambda_{\Phi_0}/2$.
For $d_2(\Phi,\Phi_0)<\eta$, it follows from \eqref{annulus} with
$\rho=1/2$ and $R=2$ that, for every $\xi\in\Sphere^n$ and $w\in\xi^\perp$,
\[
  |D^2\Phi(\xi)[w,w]-D^2\Phi_0(\xi)[w,w]|
  \leq\tfrac12\lambda_{\Phi_0}|w|^2.
\]
Since $\lambda_{\Phi_0}|w|^2\leq D^2\Phi_0(\xi)[w,w]\leq
\Lambda_{\Phi_0}|w|^2$ for $w\in\xi^\perp$, it follows that
\[
 \lambda |w|^2\leq D^2\Phi(\xi)[w,w]\leq
 (\Lambda_{\Phi_0}+\lambda_{\Phi_0}/2)|w|^2\leq\Lambda |w|^2,
\]
which proves \eqref{common}.

For $p,w\in\R^n$, let $\xi=(e-Ep)/|e-Ep|$ and
$(Ew)^\top=Ew-\langle Ew,\xi\rangle\xi$. Since $E^TE=I$ and $E^Te=0$,
we have $|e-Ep|^2=1+|p|^2$ and
\[
  |(Ew)^\top|^2=|w|^2-\frac{(p\cdot w)^2}{1+|p|^2}
  \geq |w|^2-\frac{|p|^2|w|^2}{1+|p|^2}=\frac{|w|^2}{1+|p|^2}.
\]
Differentiating $\Phi(ty)=t\Phi(y)$ with respect to $y$ gives
$D\Phi(ty)=D\Phi(y)$ for $t>0$ and $y\ne0$. Differentiating
$D\Phi(ty)=D\Phi(y)$ with respect to $t$ and $y$, respectively, we obtain
\[
  D^2\Phi(ty)y=0,\qquad tD^2\Phi(ty)=D^2\Phi(y).
\]
It follows with $t=|e-Ep|$ and $y=\xi$ that
\[
  D^2\phi(p)[w,w]=D^2\Phi(e-Ep)[Ew,Ew]
  =\frac{D^2\Phi(\xi)[(Ew)^\top,(Ew)^\top]}{\sqrt{1+|p|^2}}.
\]
Applying \eqref{common} to $(Ew)^\top$ and using $|(Ew)^\top|\leq|w|$,
we obtain \eqref{graphEll}.
This completes the proof.
\end{proof}

In the following two lemmas and their proofs, we take $\eta$,
$\lambda$ and $\Lambda$ as in Lemma~\ref{ellipticity}. Unless otherwise
indicated, $C$ denotes a positive constant depending only on $n$,
$\lambda$ and $\Lambda$ and may vary from line to line.
Under the assumption $|Dh|\leq1$, \eqref{graphEll} yields uniform
ellipticity bounds for $D^2\phi(Dh)$, which allow us to estimate
$[Dh]_{C^{0,\beta}(D_{a/2})}$ independently of $\Phi$ and the choice
of the frame $(E,e)$.

\begin{lemma}\label{estimate}
Let $\Phi_0,\Phi\in\I_n$ satisfy $d_2(\Phi,\Phi_0)<\eta$ and suppose
that the graph $X$ is $\Phi$-stationary in $D_a$. If $|Dh|\leq1$
in $D_a$, then
\begin{equation}\label{holder}
  [Dh]_{C^{0,\beta}(D_{a/2})}
  \leq C a^{-\beta}\|Dh\|_{L^\infty(D_a)},
\end{equation}
for some $\beta\in(0,1)$ and $C>0$ depending only on $n$,
$\lambda$ and $\Lambda$.
\end{lemma}

\begin{proof}
Following Chen and Lan \cite[proof of Lemma~2.2]{CLan}, we derive
the equation satisfied by each $\partial_i h$ in order to apply
the De Giorgi--Nash theorem.
Replacing $\zeta$ by $-\partial_i\zeta$ in \eqref{graphfirst} and
integrating by parts, we obtain
\begin{equation}\label{linearized}
  0=-\int_{D_a} D\phi(Dh)\cdot\partial_i D\zeta\,du
  =\int_{D_a}D^2\phi(Dh)D(\partial_i h)\cdot D\zeta\,du,
  \qquad 1\leq i\leq n.
\end{equation}

For $0<r<a$, the function $v_i(u)=(\partial_i h)(ru)$ belongs
to $H^1(D_1)$ since $\overline D_r\subset D_a$ and $h\in C^\infty(D_a)$.
Extending $\zeta\in C_c^\infty(D_1)$ by zero to $\R^n$, we take
$\zeta(\cdot/r)$ as a test function in \eqref{linearized}.
The change of variables $x=ru$ and $Dv_i(u)=rD(\partial_i h)(ru)$ give
\[
  \begin{aligned}
    0&=\int_{D_r}D^2\phi(Dh(x))D(\partial_i h)(x)\cdot\frac1r D\zeta(x/r)\,dx\\
     &=r^{n-2}\int_{D_1}D^2\phi(Dh(ru))Dv_i(u)\cdot D\zeta(u)\,du.
  \end{aligned}
\]
Since $|Dh|\leq1$, \eqref{graphEll} gives
$2^{-3/2}\lambda I\leq D^2\phi(Dh(ru))\leq\Lambda I$ for $u\in D_1$.
By the De Giorgi--Nash theorem \cite[Theorem~3.17]{FR}, there exists
$\beta\in(0,1)$ depending only on $n$, $\lambda$ and $\Lambda$ such that
\[
  r^\beta[\partial_i h]_{C^{0,\beta}(D_{r/2})}
  =[v_i]_{C^{0,\beta}(D_{1/2})}
  \leq C\|v_i\|_{L^2(D_1)}
  \leq C\|Dh\|_{L^\infty(D_a)}.
\]
\begin{samepage}
For distinct $u,v\in D_{a/2}$ and $2\max\{|u|,|v|\}<r<a$,
both $u$ and $v$ belong to $D_{r/2}$, so summing over~$i$~gives
\[
  \frac{|Dh(u)-Dh(v)|}{|u-v|^\beta}
  \leq\sum_{i=1}^n[\partial_i h]_{C^{0,\beta}(D_{r/2})}
  \leq Cr^{-\beta}\|Dh\|_{L^\infty(D_a)}.
\]
Letting $r\rightarrow a^-$ with $u$ and $v$ fixed and then taking the
supremum over all distinct $u,v\in D_{a/2}$, we obtain \eqref{holder}.
This completes the proof.
\end{samepage}
\end{proof}

In Section~\ref{compact}, both the integrand $\Phi_j$ and the
tangent plane may vary with $j$. We now use \eqref{holder} to
obtain a subsequence of the graph functions converging in $C^1$.
Since $\Phi_0$ need not be invariant under rotations, we also
pass to the limit in $(E_j,e_j)$ to determine the equation
satisfied by the~limit~function.

\begin{lemma}\label{graphlimit}
Let $a>0$ and let $\Phi_j,\Phi_0\in\I_n$ satisfy $d_2(\Phi_j,\Phi_0)\to0$ as $j\to\infty$. For each $j$, let $e_j\in \Sphere^n$ and let $E_j:\R^n\to e_j^\perp$ be a linear isometry with $W(E_j)=e_j$. Suppose that the smooth graph
\[
 X_j(u)=b_j+E_ju+h_j(u)e_j,\qquad u\in D_{2a},
\]
with the unit normal given by \eqref{normal}, is $\Phi_j$-stationary in $D_{2a}$. Assume that $(b_j)$ is bounded and
\[
 h_j(0)=0,\qquad Dh_j(0)=0,\qquad |Dh_j|\leq1\quad\text{in }D_{2a}.
\]
Then, up to a subsequence, as $j\to\infty$,
\[
 \begin{aligned}
 (b_j,E_j,e_j)&\to(b,E,e),\\
 h_j&\to h,\qquad X_j\to X\quad\text{in }C^1(\overline D_a),
 \end{aligned}
\]
where $e\in \Sphere^n$, $E:\R^n\to e^\perp$ is a linear isometry with $W(E)=e$ and $X(u)=b+Eu+h(u)e$. Moreover, $h\in C^\infty(D_a)$ and
\[
 h(0)=0,\qquad Dh(0)=0,\qquad |Dh|\leq1\quad\text{on }\overline D_a.
\]
For $\phi_0(p)=\Phi_0(e-Ep)$, the limit function $h$ satisfies
\[
 \operatorname{div}(D\phi_0(Dh))=0\quad\text{in }D_a.
\]
\end{lemma}

\begin{proof}
Integrating along the segment from $0$ to $u\in\overline D_a$
and using $h_j(0)=0$ and $|Dh_j|\leq1$, we obtain
\[
  |h_j(u)|=\left|\int_0^1 Dh_j(tu)\cdot u\,dt\right|\leq |u|\leq a.
\]
For all sufficiently large $j$, we have $d_2(\Phi_j,\Phi_0)<\eta$,
so \eqref{holder} with $a$ replaced by $2a$ and the continuity of
$Dh_j$ on $\overline D_a$ give
\[
  [Dh_j]_{C^{0,\beta}(\overline D_a)}
  \leq\frac{C}{(2a)^\beta}\|Dh_j\|_{L^\infty(D_{2a})}
  \leq\frac{C}{(2a)^\beta},
\]
where $C$ and $\beta$ depend only on $n$, $\lambda$ and $\Lambda$.
Since $(b_j)$ is bounded and the columns of $(E_j,e_j)$ are orthonormal, there exists a subsequence along which $(b_j,E_j,e_j)\to(b,E,e)$ as $j\to\infty$. Applying the Arzel\`a--Ascoli theorem to $(h_j,Dh_j)$ on $\overline D_a$, we may further assume that
\[
 h_j\to h\quad\text{in }C^1(\overline D_a)\quad\text{as }j\to\infty.
\]
Thus $h(0)=0$, $Dh(0)=0$, $|Dh|\leq1$ on $\overline D_a$ and
\[
  [Dh]_{C^{0,\beta}(\overline D_a)}
  \leq\liminf_{j\rightarrow\infty}[Dh_j]_{C^{0,\beta}(\overline D_a)}
  \leq\frac{C}{(2a)^\beta}.
\]
Letting $j\rightarrow\infty$ in $E_j^TE_j=I$, $E_j^Te_j=0$,
$|e_j|=1$ and $W(E_j)=e_j$, we obtain
\[
  E^TE=I,\qquad E^Te=0,\qquad |e|=1,\qquad W(E)=e,
\]
so that $E:\R^n\to e^\perp$ is a linear isometry. It follows from
$X_j(u)=b_j+E_ju+h_j(u)e_j$ and $DX_j=E_j+e_j\otimes Dh_j$ that
\[
  X_j\rightarrow X\quad\text{in }C^1(\overline D_a)
  \quad\text{as }j\rightarrow\infty,
\]
where $X(u)=b+Eu+h(u)e$.

To pass to the limit in \eqref{graphfirst} for $X_j$, set
$\phi_j(p)=\Phi_j(e_j-E_jp)$. For $m=1,2$ and $w_1,\ldots,w_m\in\R^n$, differentiating with respect to $p$ gives
\[
  D^m\phi_j(p)[w_1,\ldots,w_m]
  =(-1)^mD^m\Phi_j(e_j-E_jp)[E_jw_1,\ldots,E_jw_m].
\]
For $|p|\leq1$,
\[
 |(e_j-E_jp)-(e-Ep)|\leq |e_j-e|+\|E_j-E\|\to0
 \quad\text{as }j\to\infty.
\]
Since $1\leq|e_j-E_jp|=|e-Ep|=\sqrt{1+|p|^2}\leq\sqrt2$
for $|p|\leq1$, we have, for all sufficiently large $j$,
\[
 \tfrac12\leq |(1-t)(e-Ep)+t(e_j-E_jp)|\leq2,
 \qquad |p|\leq1,\quad 0\leq t\leq1.
\]
By the mean value theorem and the chain rule, we have
\[
 \|\Phi_0(e_j-E_j\,\cdot)-\Phi_0(e-E\,\cdot)\|_{C^2(\overline D_1)}
 \leq C(n,\Phi_0)(|e_j-e|+\|E_j-E\|).
\]
Here $C(n,\Phi_0)$ depends only on $n$ and the $C^3$ norm of
$\Phi_0$ on $\{1/2\leq|z|\leq2\}$. It follows from~\eqref{annulus}~that
\[
 \|\phi_j-\phi_0\|_{C^2(\overline D_1)}
 \leq C(n,1,2)d_2(\Phi_j,\Phi_0)+C(n,\Phi_0)(|e_j-e|+\|E_j-E\|)
 \to0\quad\text{as }j\to\infty.
\]
Since $|Dh_j|,|Dh|\leq1$, \eqref{graphEll} with $\Phi=\Phi_0$ gives
\[
  \begin{aligned}
    \|D\phi_j(Dh_j)-D\phi_0(Dh)\|_{L^\infty(D_a)}
    &\leq\|D\phi_j-D\phi_0\|_{C^0(\overline D_1)}
      +\Lambda\|Dh_j-Dh\|_{L^\infty(D_a)}\\
    &\rightarrow0\quad\text{as }j\rightarrow\infty.
  \end{aligned}
\]
Extending $\zeta\in C_c^\infty(D_a)$ by zero to $D_{2a}$ and applying
\eqref{graphfirst} to $X_j$, we obtain
\begin{equation}\label{weaklimit}
  \int_{D_a}D\phi_0(Dh)\cdot D\zeta\,du
  =\lim_{j\rightarrow\infty}\int_{D_a}D\phi_j(Dh_j)\cdot D\zeta\,du=0.
\end{equation}

It remains to prove that $h\in C^\infty(D_a)$. Since $h\in C^{1,\beta}(\overline D_a)$, it suffices to prove that, for every integer $k\geq0$,
\[
 h\in C^{k+1,\beta}_{\rm loc}(D_a)\quad\Longrightarrow\quad
 h\in C^{k+2,\beta}_{\rm loc}(D_a).
\]
Suppose that $h\in C^{k+1,\beta}_{\rm loc}(D_a)$ and fix
$D_{3r}(u_0)\Subset D_a$ and a coordinate unit vector $v$.
For $0<|\tau|<r$ and $u\in D_{2r}(u_0)$,
$u+\tau v\in D_{3r}(u_0)$, so we may set
\[
  w_\tau(u)=\frac{h(u+\tau v)-h(u)}{\tau},\qquad
  A_\tau(u)=\int_0^1 D^2\phi_0\big((1-t)Dh(u)+tDh(u+\tau v)\big)\,dt.
\]
Integrating $\frac{d}{dt}D\phi_0((1-t)Dh(u)+tDh(u+\tau v))$ over $[0,1]$,
we obtain
\[
  \frac{D\phi_0(Dh(u+\tau v))-D\phi_0(Dh(u))}{\tau}
  =A_\tau(u)\frac{Dh(u+\tau v)-Dh(u)}{\tau}
  =A_\tau(u)Dw_\tau(u).
\]
To derive the equation satisfied by $w_\tau$, let $\zeta\in C_c^\infty(D_{2r}(u_0))$ and extend $\zeta$ by zero to $\R^n$. Since $0<|\tau|<r$,
\[
 \operatorname{supp}\zeta\ \cup\ (\operatorname{supp}\zeta+\tau v)
 \Subset D_{3r}(u_0)\Subset D_a.
\]
Taking $(\zeta(\cdot-\tau v)-\zeta)/\tau$ as a test function in \eqref{weaklimit}, we obtain
\[
 0=\frac1\tau\int_{D_a}D\phi_0(Dh(x))\cdot D\zeta(x-\tau v)\,dx
 -\frac1\tau\int_{D_a}D\phi_0(Dh(x))\cdot D\zeta(x)\,dx .
\]
Setting $u=x-\tau v$ in the first integral gives
\begin{equation}\label{diffweak}
 \begin{aligned}
 0&=\int_{D_{2r}(u_0)}
 \frac{D\phi_0(Dh(u+\tau v))-D\phi_0(Dh(u))}{\tau}\cdot D\zeta(u)\,du\\
 &=\int_{D_{2r}(u_0)} A_\tau Dw_\tau\cdot D\zeta\,du .
 \end{aligned}
\end{equation}

For $u\in D_{2r}(u_0)$, the fundamental theorem of calculus gives
\begin{equation}\label{diffbound}
 \begin{aligned}
 w_\tau(u)
 &=\frac1\tau\int_0^1\frac{d}{dt}h(u+t\tau v)\,dt
 =\int_0^1\partial_vh(u+t\tau v)\,dt,\\
 |w_\tau(u)|&\leq\int_0^1|Dh(u+t\tau v)|\,dt\leq1.
 \end{aligned}
\end{equation}
Moreover, for $0\leq t\leq1$, $|(1-t)Dh(u)+tDh(u+\tau v)|\leq1$ and
\[
  \|(1-t)Dh+tDh(\cdot+\tau v)\|_{C^{k,\beta}(D_{2r}(u_0))}
  \leq \|Dh\|_{C^{k,\beta}(D_{3r}(u_0))}.
\]
It follows from \eqref{graphEll} that
$2^{-3/2}\lambda I\leq A_\tau\leq\Lambda I$, and the chain rule gives
\begin{equation}\label{diffcoef}
  \sup_{0<|\tau|<r}\|A_\tau\|_{C^{k,\beta}(D_{2r}(u_0))}
  \leq C_1\|\phi_0\|_{C^{k+3}(\overline D_1)}
  \big(1+\|Dh\|_{C^{k,\beta}(D_{3r}(u_0))}\big)^{k+1}<\infty,
\end{equation}
where $C_1$ depends only on $n$, $k$, $\beta$ and $r$.

For each fixed $\tau$ with $0<|\tau|<r$, the assumption
$h\in C^{k+1,\beta}_{\rm loc}(D_a)$ gives
$w_\tau\in C^{k+1,\beta}(\overline{D_{2r}(u_0)})$.
Taking $\zeta(u)=\varphi((u-u_0)/(2r))$ with $\varphi\in C_c^\infty(D_1)$
in \eqref{diffweak} and substituting $u=u_0+2rx$, we obtain
\[
  0=(2r)^{n-2}\int_{D_1} A_\tau(u_0+2rx)
    D_x\big(w_\tau(u_0+2rx)\big)\cdot D\varphi(x)\,dx.
\]
By \eqref{diffcoef} and the change of variables $u=u_0+2rx$,
\[
 \sup_{0<|\tau|<r}\|A_\tau(u_0+2r\,\cdot)\|_{C^{k,\beta}(D_1)}
 \leq C(n,k,\beta,r)
 \sup_{0<|\tau|<r}\|A_\tau\|_{C^{k,\beta}(D_{2r}(u_0))}<\infty,
\]
where $C(n,k,\beta,r)$ depends only on $n$, $k$, $\beta$ and $r$.
\begin{samepage}
Since $2^{-3/2}\lambda I\leq A_\tau\leq\Lambda I$, we may apply
the interior Schauder estimates on $D_1$, namely
\cite[Theorem~2.28]{FR} for $k=0$ and \cite[Corollary~2.29]{FR}
for $k\geq1$.
Using $D_x^\alpha(w_\tau(u_0+2rx))=(2r)^{|\alpha|}
(D^\alpha w_\tau)(u_0+2rx)$ for $|\alpha|\leq k+1$ and
\eqref{diffbound}, we obtain
\begin{equation}\label{diffregular}
  \begin{aligned}
    \|w_\tau\|_{C^{k+1,\beta}(D_r(u_0))}
    &\leq C(n,k,\beta,r)\|w_\tau(u_0+2r\,\cdot)\|_{C^{k+1,\beta}(D_{1/2})}\\
    &\leq C_{k,r}\|w_\tau(u_0+2r\,\cdot)\|_{L^\infty(D_1)}\\
    &=C_{k,r}\|w_\tau\|_{L^\infty(D_{2r}(u_0))}\leq C_{k,r},
  \end{aligned}
\end{equation}
where $C_{k,r}$ depends only on $n$, $k$, $r$, $\beta$, $\lambda$,
$\Lambda$, $\|\phi_0\|_{C^{k+3}(\overline D_1)}$ and
$\|Dh\|_{C^{k,\beta}(D_{3r}(u_0))}$ and is independent of $\tau$ and $v$.
\end{samepage}

\begin{samepage}
It follows from \eqref{diffbound} that
\[
  \|w_\tau-\partial_v h\|_{L^\infty(D_r(u_0))}
  \leq |\tau|^\beta[Dh]_{C^{0,\beta}(D_{2r}(u_0))}
  \rightarrow0\quad\text{as }\tau\rightarrow0.
\]
By \eqref{diffregular} and the Arzel\`a--Ascoli theorem, there exists
a sequence $(\tau_\ell)$ such that $\tau_\ell\rightarrow0$ and
$w_{\tau_\ell}\rightarrow\partial_v h$ in $C^{k+1}(\overline{D_r(u_0)})$
as $\ell\rightarrow\infty$. Hence
\[
  [D^{k+1}\partial_v h]_{C^{0,\beta}(D_r(u_0))}
  \leq\liminf_{\ell\rightarrow\infty}
  [D^{k+1}w_{\tau_\ell}]_{C^{0,\beta}(D_r(u_0))}\leq C_{k,r}.
\]
\end{samepage}
Since $u_0$ and the coordinate unit vector $v$ are arbitrary,
$h\in C^{k+2,\beta}_{\rm loc}(D_a)$ and hence, by induction,
$h\in C^\infty(D_a)$. Integrating by parts in \eqref{weaklimit},
we obtain
\[
  0=\int_{D_a}D\phi_0(Dh)\cdot D\zeta\,du
  =-\int_{D_a}\operatorname{div}(D\phi_0(Dh))\,\zeta\,du,
  \qquad \zeta\in C_c^\infty(D_a).
\]
Since $\zeta$ is arbitrary, it follows that
$\operatorname{div}(D\phi_0(Dh))=0$ in $D_a$.
This completes the proof.
\end{proof}

\subsection{First and second variations in local coordinates}\label{localcoordinates}

In this subsection, we express the first and second variations of \eqref{functional} in positive charts. These formulas will be used in Section~\ref{compact} to pass to the limit in the stability inequality.

For $F:M^n\to\R^{n+1}$ as in \eqref{functional}, let
$\psi:V\to M^\circ$ be a positive chart and set $X=F\circ\psi$.
Since $d\mu_F=|W(DX)|\,du$ in this chart, the positive
one-homogeneity of $\Phi$ gives, for every open set $U\Subset V$,
\[
  A_\Phi(F;\psi(U))=\int_U L_\Phi(DX)\,du,\qquad
  L_\Phi(P)=\Phi(W(P))\quad\text{if }\operatorname{rank}P=n.
\]

Given $Y,Z\in C_c^\infty(M^\circ,\R^{n+1})$, we have, with respect
to the metric induced by $F$,
\[
  |d(F+tY+sZ)_q(\xi)|
  \geq\big(1-|t|\|dY\|_{L^\infty(M)}-|s|\|dZ\|_{L^\infty(M)}\big)|\xi|,
  \qquad \xi\in T_qM,
\]
so $F+tY+sZ$ is an immersion whenever
$|t|\|dY\|_{L^\infty(M)}+|s|\|dZ\|_{L^\infty(M)}<1$.
For an open set $\Omega\Subset M^\circ$ containing
$\operatorname{supp}Y\cup\operatorname{supp}Z$, let
\[
  \begin{aligned}
    \delta A_\Phi(F)[Y]&=\left.\frac{d}{dt}A_\Phi(F+tY;\Omega)\right|_{t=0},\\
    \delta^2A_\Phi(F)[Y,Z]&=\left.\frac{\partial^2}{\partial t\,\partial s}
       A_\Phi(F+tY+sZ;\Omega)\right|_{t=s=0}.
  \end{aligned}
\]
Since $F+tY+sZ=F$ outside $\operatorname{supp}Y\cup\operatorname{supp}Z$,
$\delta A_\Phi(F)[Y]$ and $\delta^2A_\Phi(F)[Y,Z]$ are independent
of the choice of $\Omega$.

To apply the stability inequality to a sum of variation fields
supported in different charts, we shall need the mixed second
variation of \eqref{functional}.

\begin{lemma}\label{variation}
Let $Y,Z\in C_c^\infty(M^\circ,\R^{n+1})$. Choose a finite family
of positive charts $\psi:D_r\to M^\circ$ and functions
$\chi_\psi\in C_c^\infty(\psi(D_r))$ such that, after extension by zero,
\[
 \chi_\psi\geq0,\qquad \sum_\psi\chi_\psi=1\quad\text{on }\operatorname{supp}Y.
\]
Then the first and second variations of \eqref{functional} are given by
\begin{equation}\label{localvar}
  \begin{aligned}
    \delta A_\Phi(F)[Y]
    &=\sum_\psi\int_{D_r}(\chi_\psi\circ\psi)
      DL_\Phi(D(F\circ\psi))[D(Y\circ\psi)]\,du,\\
    \delta^2A_\Phi(F)[Y,Z]
    &=\sum_\psi\int_{D_r}(\chi_\psi\circ\psi)
      D^2L_\Phi(D(F\circ\psi))[D(Y\circ\psi),D(Z\circ\psi)]\,du.
  \end{aligned}
\end{equation}
In particular, $\delta A_\Phi(F)$ is linear and $\delta^2 A_\Phi(F)$
is a symmetric bilinear form. If $\operatorname{supp}Y\subset\psi(D_r)$,
both formulas hold with this chart alone and with the factor
$\chi_\psi\circ\psi$ omitted.
\end{lemma}

\begin{proof}
Let $P$ be an $(n+1)\times n$ matrix of rank $n$ and $B$ an
$n\times n$ matrix with $\det B>0$. For $\Phi\in\I_n$, the homogeneity
of $\Phi$ and $W(PB)=(\det B)W(P)$ give
\[
  L_{\Phi}(PB)=\Phi\big((\det B)W(P)\big)=(\det B)L_{\Phi}(P).
\]
Differentiating with respect to $P$ in the directions
$H_1,\ldots,H_m\in\R^{(n+1)\times n}$, we obtain
\begin{equation}\label{covariance}
  D^mL_{\Phi}(PB)[H_1B,\ldots,H_mB]
  =(\det B)D^mL_{\Phi}(P)[H_1,\ldots,H_m],\qquad m=1,2.
\end{equation}

Let $\nu_{t,s}$ be the unit normal along $F+tY+sZ$ chosen
continuously in $(t,s)$ with $\nu_{0,0}=\nu$. In a positive chart $\psi$,
\[
 \frac{W(D((F+tY+sZ)\circ\psi))}{|W(D((F+tY+sZ)\circ\psi))|}
 \cdot(\nu_{t,s}\circ\psi)\in\{-1,1\}.
\]
Since the scalar product is continuous in $(t,s)$ and equals $1$
at $(0,0)$, the chart remains positive for $|t|+|s|$ sufficiently small.
On the overlap of two positive charts $\psi$ and $\widetilde\psi$,
let $T=\widetilde\psi^{-1}\circ\psi$. Then $\det DT>0$ and
\[
  D(G\circ\psi)
  =\big(D(G\circ\widetilde\psi)\circ T\big)DT,
  \qquad G=F,Y,Z.
\]
Applying \eqref{covariance} with $B=DT$ gives, in particular,
\[
  \begin{aligned}
    &D^2L_\Phi(D(F\circ\psi))[D(Y\circ\psi),D(Z\circ\psi)]\\
    &\quad=\Bigl(\bigl(
       D^2L_\Phi(D(F\circ\widetilde\psi))
       [D(Y\circ\widetilde\psi),D(Z\circ\widetilde\psi)]
       \bigr)\circ T\Bigr)\det DT.
  \end{aligned}
\]

Since $F+tY+sZ$ and $F+sZ$ agree outside $\operatorname{supp}Y$,
the choice of the functions $\chi_\psi$ gives
\[
  \begin{aligned}
    &A_\Phi(F+tY+sZ;\Omega)-A_\Phi(F+sZ;\Omega)\\
    &\quad=\sum_\psi\int_{D_r}(\chi_\psi\circ\psi)
    \Big[L_\Phi\big(D((F+tY+sZ)\circ\psi)\big)
    -L_\Phi\big(D((F+sZ)\circ\psi)\big)\Big]\,du.
  \end{aligned}
\]
By the compactness of the supports of the functions $\chi_\psi$ and
the smoothness of $L_\Phi$ on matrices of rank $n$, we may differentiate
under the integral sign. In each positive chart $\psi$, the chain rule gives
\[
 \begin{aligned}
 &\left.\frac{\partial}{\partial t}L_\Phi\big(D((F+tY)\circ\psi)\big)\right|_{t=0}
 =DL_\Phi(D(F\circ\psi))[D(Y\circ\psi)],\\
 &\left.\frac{\partial^2}{\partial t\,\partial s}
 L_\Phi\big(D((F+tY+sZ)\circ\psi)\big)\right|_{t=s=0}\\
 &\qquad=D^2L_\Phi(D(F\circ\psi))[D(Y\circ\psi),D(Z\circ\psi)] .
 \end{aligned}
\]
Thus, evaluating the first derivative with respect to $t$ and the
mixed derivative with respect to $t$ and $s$ at $(0,0)$, we
obtain \eqref{localvar}.

For $Y_1,Y_2,Z\in C_c^\infty(M^\circ,\R^{n+1})$, choose a common partition of unity on the union of the supports of $Y_1,Y_2,Z$. Substituting
\[
 D((c_1Y_1+c_2Y_2)\circ\psi)=c_1D(Y_1\circ\psi)+c_2D(Y_2\circ\psi)
\]
in \eqref{localvar}, we obtain, for $c_1,c_2\in\R$,
\[
 \begin{aligned}
 \delta A_\Phi(F)[c_1Y_1+c_2Y_2]
 &=\sum_{i=1}^2c_i\,\delta A_\Phi(F)[Y_i],\\
 \delta^2 A_\Phi(F)[c_1Y_1+c_2Y_2,Z]
 &=\sum_{i=1}^2c_i\,\delta^2 A_\Phi(F)[Y_i,Z].
 \end{aligned}
\]
By \eqref{localvar} and the symmetry of $D^2L_\Phi$, we have
\[
  \delta^2 A_\Phi(F)[Y,Z]=\delta^2 A_\Phi(F)[Z,Y],
\]
so that $\delta^2 A_\Phi(F)$ is a symmetric bilinear form.

\begin{samepage}
If $\operatorname{supp}Y\subset\psi(D_r)$, choose
$\chi_\psi\in C_c^\infty(\psi(D_r))$ with $\chi_\psi=1$ on
$\operatorname{supp}Y$. Then
\[
 (\chi_\psi\circ\psi)D(Y\circ\psi)=D(Y\circ\psi)
\]
and hence, by \eqref{localvar},
\[
 \begin{aligned}
 \delta A_\Phi(F)[Y]&=\int_{D_r} DL_\Phi(D(F\circ\psi))[D(Y\circ\psi)]\,du,\\
 \delta^2 A_\Phi(F)[Y,Z]&=\int_{D_r}D^2L_\Phi(D(F\circ\psi))[D(Y\circ\psi),D(Z\circ\psi)]\,du.
 \end{aligned}
\]
This completes the proof.
\end{samepage}
\end{proof}

\section{A complete nonflat limit}\label{compact}

In this section, we construct a complete nonflat $\Phi_0$-stable immersion from a sequence of $\Phi_j$-stable immersions by a blow-up argument. For $\Phi_0\in\B_n$, this construction will yield the contradiction needed to control the Gauss map on intrinsic balls.

For an immersion $\widehat F_j:M_j^n\to\R^{n+1}$, let $\widehat d_j$ and $\widehat B_{M_j}(p,R)$ denote the induced distance and the corresponding intrinsic ball, respectively.

\begin{proposition}\label{blow}
Let $\Phi_0,\Phi_j\in\I_n$ satisfy $d_2(\Phi_j,\Phi_0)\to0$ as $j\to\infty$. For each $j$, let $\widehat F_j:M_j^n\to\R^{n+1}$ be a smooth two-sided immersion with a global unit normal $\nu_j$. Suppose that $(\widehat F_j,\nu_j)$ is $\Phi_j$-stable in $\widehat B_{M_j}(p_j,R_j)\Subset M_j^\circ$ and that
\begin{equation}\label{failure}
  \diam\nu_j(\widehat B_{M_j}(p_j,R_j/j))\geq\frac1{10}.
\end{equation}
Then there exist a connected manifold $N^n$ without boundary and a
complete smooth two-sided immersion $X:N\to\R^{n+1}$ with a global
unit normal $\nu$ such that $(X,\nu)$ is $\Phi_0$-stable on $N$.
Moreover, there exist $y,z\in N$ such that
\[
 |\nu(y)-\nu(z)|\geq1/20.
\]
\end{proposition}

Throughout this section, we assume the hypotheses of
Proposition~\ref{blow} and set $U_j=\widehat B_{M_j}(p_j,R_j)$
and $R_0=1/16$. Whenever we pass to a subsequence, we retain the
same notation. To obtain a nonflat limit, we first choose the
center and the scale so that two points with distinct unit normals
remain in a fixed ball and Lemma~\ref{graph} applies with $a=2R_0$
on expanding intrinsic balls.

\begin{lemma}\label{rescale}
For each $j\geq2$, there exist $o_j\in U_j$, $s_j>0$ and $H_j\geq j/2$
such that the immersion
\[
 F_j=\frac{\widehat F_j-\widehat F_j(o_j)}{s_j}
\]
with unit normal $\nu_j$ is $\Phi_j$-stable in $U_j$ and has the
following properties. Let $d_j=\widehat d_j/s_j$ be the distance
induced by $F_j$ and let $B_{M_j}(x,s)$ be the corresponding intrinsic ball.

\textup{(i)} There exist $y_j,z_j\in U_j$ such that
\begin{equation}\label{marked}
  \max\{d_j(o_j,y_j),d_j(o_j,z_j)\}<2,\qquad
  |\nu_j(y_j)-\nu_j(z_j)|\geq1/20.
\end{equation}

\textup{(ii)} For every $x\in B_{M_j}(o_j,H_j/2)$,
\begin{equation}\label{chartball}
 B_{M_j}(x,6R_0)\Subset U_j,\qquad
 |\nu_j(y)-\nu_j(x)|<1/20\quad\text{for }y\in B_{M_j}(x,6R_0).
\end{equation}
\end{lemma}

\begin{proof}
By \eqref{failure}, there exist $y_j',z_j'\in\widehat B_{M_j}(p_j,R_j/j)$ such that
\[
 |\nu_j(y_j')-\nu_j(z_j')|>1/20 .
\]
For $x\in U_j$, set
\begin{equation}\label{rho}
  \rho_j(x)=\inf\left\{\max\{\widehat d_j(x,y),\widehat d_j(x,z)\}:
  y,z\in U_j,\ |\nu_j(y)-\nu_j(z)|\geq1/20\right\}.
\end{equation}
Taking $y=y_j'$ and $z=z_j'$ in \eqref{rho} and using the triangle
inequality, we obtain
\[
  \rho_j(x)\leq\widehat d_j(x,p_j)+R_j/j,\qquad
  \rho_j(p_j)\leq R_j/j.
\]
\begin{samepage}
On the other hand, for each $x\in U_j$, the continuity of $\nu_j$
gives $\delta=\delta(j,x)>0$ such that $\widehat B_{M_j}(x,\delta)\subset U_j$ and
$|\nu_j(y)-\nu_j(x)|<1/40$ for $y\in\widehat B_{M_j}(x,\delta)$. Hence
\[
  |\nu_j(y)-\nu_j(z)|\leq|\nu_j(y)-\nu_j(x)|+|\nu_j(x)-\nu_j(z)|<1/20,
  \qquad y,z\in\widehat B_{M_j}(x,\delta),
\]
which implies $\rho_j(x)\geq\delta>0$ by \eqref{rho}.
\end{samepage}
For $x,x',y,z\in U_j$, the triangle inequality gives
\[
  \max\{\widehat d_j(x,y),\widehat d_j(x,z)\}
  \leq\widehat d_j(x,x')+\max\{\widehat d_j(x',y),\widehat d_j(x',z)\}.
\]
Taking the infimum over $y,z$ as in \eqref{rho} and then
interchanging $x$ and $x'$, we obtain
\[
  |\rho_j(x)-\rho_j(x')|\leq\widehat d_j(x,x'),\qquad x,x'\in U_j.
\]

Since $U_j\Subset M_j^\circ$, the set
$\{x\in M_j:\widehat d_j(p_j,x)\leq R_j/2\}$ is compact.
As $\rho_j$ is continuous and $\rho_j(x)>0$ for $x\in U_j$,
we may choose $o_j$ in this set such that, with $s_j=\rho_j(o_j)$,
\begin{equation}\label{scale}
  H_j:=\frac{R_j/2-\widehat d_j(p_j,o_j)}{s_j}
  =\max_{\widehat d_j(p_j,x)\leq R_j/2}
  \frac{R_j/2-\widehat d_j(p_j,x)}{\rho_j(x)}
  \geq\frac{R_j}{2\rho_j(p_j)}\geq\frac j2.
\end{equation}
For $\widehat d_j(o_j,x)<H_js_j/2$, we have
\[
  R_j/2-\widehat d_j(p_j,x)
  \geq R_j/2-\widehat d_j(p_j,o_j)-\widehat d_j(o_j,x)
  >H_js_j/2.
\]
Thus $\widehat d_j(p_j,x)<R_j/2$, so \eqref{scale} gives
\[
  \rho_j(x)\geq\frac{R_j/2-\widehat d_j(p_j,x)}{H_j}>s_j/2.
\]

With $F_j$ and $d_j$ as in the statement, we have
\[
 H_j/2\geq j/4\to\infty\quad\text{as }j\to\infty,\qquad
 \rho_j(x)>s_j/2\quad\text{for }x\in B_{M_j}(o_j,H_j/2).
\]
Given an open set $U\Subset U_j$ and a smooth variation $F_{j,t}$
of $F_j$ supported in a compact subset of $U$, the map
$\widehat F_{j,t}=\widehat F_j(o_j)+s_jF_{j,t}$ is a variation of
$\widehat F_j$ with the same support. Since $d\widehat F_{j,t}=s_j\,dF_{j,t}$
and $s_j>0$, we may use the same unit normal for both immersions.
It follows that
\[
  d\mu_{\widehat F_{j,t}}=s_j^n\,d\mu_{F_{j,t}},\qquad
  A_{\Phi_j}(\widehat F_{j,t};U)=s_j^n A_{\Phi_j}(F_{j,t};U).
\]
Differentiating at $t=0$, we obtain
\[
  \left.\frac{d^m}{dt^m}A_{\Phi_j}(F_{j,t};U)\right|_{t=0}
  =s_j^{-n}\left.\frac{d^m}{dt^m}
    A_{\Phi_j}(\widehat F_{j,t};U)\right|_{t=0},\qquad m=1,2,
\]
so the $\Phi_j$-stability of $(\widehat F_j,\nu_j)$ in $U_j$
implies that of $(F_j,\nu_j)$ in $U_j$.
In view of \eqref{rho} and $\rho_j(o_j)=s_j>0$, we may choose
$y_j,z_j\in U_j$ with $|\nu_j(y_j)-\nu_j(z_j)|\geq1/20$ and
\[
 \max\{\widehat d_j(o_j,y_j),\widehat d_j(o_j,z_j)\}<2s_j,
\]
which proves \eqref{marked}.

It remains to prove \eqref{chartball}. Fix $j\geq2$ and
$x\in B_{M_j}(o_j,H_j/2)$. Since $H_j\geq j/2$ by \eqref{scale} and
$H_js_j=R_j/2-\widehat d_j(p_j,o_j)$, we have
\[
  B_{M_j}(x,1/2)\subset B_{M_j}(o_j,H_j)
  \subset\widehat B_{M_j}(p_j,R_j/2)\Subset U_j.
\]
For $y,z\in B_{M_j}(x,1/2)$, the definition of $d_j$ gives
\[
  \max\{\widehat d_j(x,y),\widehat d_j(x,z)\}<s_j/2<\rho_j(x),
\]
so $|\nu_j(y)-\nu_j(z)|<1/20$ by \eqref{rho}.
Taking $z=x$ and using $6R_0<1/2$, we obtain \eqref{chartball}.
This completes the proof.
\end{proof}

For each $j\geq2$, fix $o_j$, $s_j$, $H_j$, $y_j$ and $z_j$ as in
Lemma~\ref{rescale}, and let $F_j$ and $d_j$ be the corresponding
immersion and distance. We next cover each fixed intrinsic ball
about $o_j$ by local graphs whose number is bounded independently of $j$.
Set $r=R_0/10$ and let $\mathcal P$ be a maximal subset of $D_r$
such that $|p-q|\geq r/16$ for distinct $p,q\in\mathcal P$.
By the maximality of $\mathcal P$,
$D_r\subset\bigcup_{p\in\mathcal P}D_{r/16}(p)$.
Moreover, the balls $D_{r/32}(p)$, $p\in\mathcal P$, are disjoint and
contained in $D_{33r/32}$, so that
\[
  \#\mathcal P\,|D_{r/32}|=\left|\bigcup_{p\in \mathcal P}D_{r/32}(p)\right|
  \leq |D_{33r/32}|=33^n|D_{r/32}|.
\]

Set $\mathcal P^0=\{\varnothing\}$ and $x_{j,\varnothing}=o_j$. For $a=(p_1,\ldots,p_\ell)\in\mathcal P^\ell$ and $p\in\mathcal P$, let
\[
 |a|=\ell,\qquad ap=(p_1,\ldots,p_\ell,p).
\]
Whenever $x_{j,a}\in B_{M_j}(o_j,H_j/2)$, choose $e_{j,a}=\nu_j(x_{j,a})$ and a linear isometry $E_{j,a}:\R^n\to e_{j,a}^{\perp}$ with $W(E_{j,a})=e_{j,a}$. By \eqref{chartball} and Lemma~\ref{graph}, there exists a positive chart $\psi_{j,a}:D_{2R_0}\to M_j$ with $\psi_{j,a}(0)=x_{j,a}$. We then define the centers
of the next family of charts by
\[
 x_{j,ap}=\psi_{j,a}(p),\qquad p\in\mathcal P.
\]
For $b_{j,a}=F_j(x_{j,a})$, Lemma~\ref{graph} gives
\begin{equation}\label{graphs}
  X_{j,a}(u):=F_j\circ\psi_{j,a}(u)
  =b_{j,a}+E_{j,a}u+h_{j,a}(u)e_{j,a},\qquad u\in D_{2R_0},
\end{equation}
where $h_{j,a}(0)=0$, $Dh_{j,a}(0)=0$ and $|Dh_{j,a}|<1$.

For an immersion $F_j$, it may happen that
\[
 X_{j,a}(u)=X_{j,b}(v),\qquad \psi_{j,a}(u)\ne\psi_{j,b}(v).
\]
For fixed $a,b$ and each $j$ for which both charts are defined,
we therefore consider the intrinsic distance
\[
 d^j_{ab}(u,v)=d_j(\psi_{j,a}(u),\psi_{j,b}(v)),\qquad u,v\in\overline D_r.
\]

\begin{lemma}\label{covering}
\textup{(i)} For every $K>0$, let $m_K=\lceil4(K+1)/r\rceil$. If $2rm_K<H_j/2$, then
\begin{equation}\label{cover}
 \overline B_{M_j}(o_j,K)
 \subset\bigcup_{|a|\leq m_K}\psi_{j,a}(\overline D_{r/8}),
 \qquad
 \#\{a:|a|\leq m_K\}\leq\sum_{\ell=0}^{m_K}33^{n\ell}.
\end{equation}
Moreover, if $q_j\in\overline B_{M_j}(o_j,K)$ along a subsequence,
we may pass to a further subsequence and find a fixed index $a$
with $|a|\leq m_K$ such that
\begin{equation}\label{represent}
  q_j=\psi_{j,a}(u_j),\qquad u_j\in\overline D_{r/8},\qquad
  u_j\rightarrow u\in\overline D_{r/8}\quad\text{as }j\rightarrow\infty.
\end{equation}

\textup{(ii)} There exists a common subsequence such that, for all $a,b$,
\begin{equation}\label{convergence}
  \begin{aligned}
    (b_{j,a},E_{j,a},e_{j,a})&\rightarrow(b_a,E_a,e_a),\\
    h_{j,a}&\rightarrow h_a,\qquad X_{j,a}\rightarrow X_a
      &&\text{in }C^1(\overline D_{R_0}),\\
    d^j_{ab}&\rightarrow d_{ab}
      &&\text{uniformly on }\overline D_r\times\overline D_r
  \end{aligned}
\end{equation}
as $j\rightarrow\infty$, where $X_a(u)=b_a+E_au+h_a(u)e_a$ and
$h_a\in C^\infty(D_{R_0})$, $|Dh_a|\leq1$, $E_a^TE_a=I$ and
$W(E_a)=e_a$. Along the same subsequence,
\begin{equation}\label{normallimit}
  \nu_j\circ\psi_{j,a}\rightarrow
  N_a:=\frac{e_a-E_aDh_a}{\sqrt{1+|Dh_a|^2}}
  \quad\text{uniformly on }\overline D_{R_0}\quad\text{as }j\rightarrow\infty.
\end{equation}
\end{lemma}

\begin{proof}
For $a\in\mathcal P^\ell$ with $d_j(o_j,x_{j,a})\leq 2r\ell<H_j/2$,
it follows from \eqref{distance} that
\[
 d_j(o_j,x_{j,ap})\leq d_j(o_j,x_{j,a})+2|p|<2r(\ell+1).
\]
Since $x_{j,\varnothing}=o_j$, induction gives
\begin{equation}\label{centers}
  d_j(x_{j,a},x_{j,ap})\leq2|p|<2r,\qquad
  d_j(o_j,x_{j,a})\leq2r|a|.
\end{equation}
It follows from \eqref{centers} that all the charts with $|a|\leq m$
are defined whenever $2rm<H_j/2$.

Fix $K>0$ and suppose that $2rm_K<H_j/2$.
For $q\in\overline B_{M_j}(o_j,K)$, choose a piecewise smooth curve of length
less than $K+1$ joining $o_j$ to $q$. Dividing the curve into $m_K$
arcs of equal length, we obtain points
$q_0=o_j,q_1,\ldots,q_{m_K}=q$ such that
\[
  d_j(q_\ell,q_{\ell+1})\leq (K+1)/m_K\leq r/4,
  \qquad 0\leq\ell<m_K.
\]
If $d_j(q_\ell,x_{j,a})<r/8$ for some $a$ with $|a|=\ell<m_K$, then
\[
  d_j(q_{\ell+1},x_{j,a})
  \leq d_j(q_{\ell+1},q_\ell)+d_j(q_\ell,x_{j,a})<3r/8.
\]
By \eqref{distance}, $q_{\ell+1}=\psi_{j,a}(u)$ for some $u\in D_{3r/8}$.
Taking $p\in \mathcal P$ with $|u-p|<r/16$ and using \eqref{distance} again,~we obtain
\[
  d_j(q_{\ell+1},x_{j,ap})
  =d_j(\psi_{j,a}(u),\psi_{j,a}(p))\leq2|u-p|<r/8.
\]
Since $q_0=x_{j,\varnothing}$, induction gives $d_j(q,x_{j,a})<r/8$
for some $a$ with $|a|=m_K$. Thus $q\in\psi_{j,a}(D_{r/8})$ by
\eqref{distance}. As $\#\mathcal P\leq33^n$, we have
$\#\{a:|a|\leq m_K\}=\sum_{\ell=0}^{m_K}(\#\mathcal P)^\ell
\leq\sum_{\ell=0}^{m_K}33^{n\ell}$, which proves \eqref{cover}.

Since $H_j\geq j/2$, we have $2rm_K<H_j/2$ for all sufficiently
large $j$. For $q_j\in\overline B_{M_j}(o_j,K)$ along any subsequence,
\eqref{cover} gives
\[
  q_j=\psi_{j,a_j}(u_j),\qquad |a_j|\leq m_K,\qquad u_j\in\overline D_{r/8}.
\]
Since $a_j$ takes only finitely many values and $\overline D_{r/8}$
is compact, we obtain \eqref{represent} after passing to a further subsequence.

To prove \textup{(ii)}, fix $a,b$ and take $j$ sufficiently large
that $2r\max\{|a|,|b|\}<H_j/2$.
Using $F_j(o_j)=0$ and \eqref{centers}, we obtain
$|b_{j,a}|\leq d_j(o_j,x_{j,a})\leq2r|a|$.
By \eqref{distance} and \eqref{chartball},
\[
  \psi_{j,a}(D_{2R_0})\subset B_{M_j}(x_{j,a},4R_0)\Subset U_j.
\]
Since $\psi_{j,a}$ is positive and $(F_j,\nu_j)$ is $\Phi_j$-stable
in $U_j$, Lemma~\ref{chart} implies that $X_{j,a}$ is
$\Phi_j$-stationary in $D_{2R_0}$.
By \eqref{distance}, \eqref{centers} and the triangle inequality,
we have, for $u,v,u',v'\in\overline D_r$,
\[
  \begin{aligned}
    d^j_{ab}(u,v)&\leq 2|u|+d_j(x_{j,a},o_j)+d_j(o_j,x_{j,b})+2|v|
      \leq2r(|a|+|b|+2),\\
    |d^j_{ab}(u,v)-d^j_{ab}(u',v')|
    &\leq d^j_{aa}(u,u')+d^j_{bb}(v,v')\leq2|u-u'|+2|v-v'|.
  \end{aligned}
\]
We apply Lemma~\ref{graphlimit} on $D_{2R_0}$ to $X_{j,a}$ and the
Arzel\`a--Ascoli theorem to $d^j_{ab}$. Since there are only countably
many pairs $(a,b)$, a diagonal argument gives a common subsequence
such that \eqref{convergence} holds. Lemma~\ref{graphlimit} also gives
$h_a\in C^\infty(D_{R_0})$, $|Dh_a|\leq1$, $E_a^TE_a=I$ and $W(E_a)=e_a$.
Letting $j\to\infty$ in \eqref{normal} for $X_{j,a}$ and using
\eqref{convergence}, we obtain \eqref{normallimit}.
This completes the proof.
\end{proof}

In what follows, we work with the subsequence in
Lemma~\ref{covering}\textup{(ii)}.
By \eqref{convergence}, for $u,v\in D_r$ we have
\[
  |X_a(u)-X_b(v)|=\lim_{j\rightarrow\infty}|X_{j,a}(u)-X_{j,b}(v)|
  \leq\lim_{j\rightarrow\infty}d^j_{ab}(u,v)=d_{ab}(u,v),
\]
so that $d_{ab}(u,v)=0$ implies $X_a(u)=X_b(v)$.
On
\[
 \bigcup_{\ell=0}^{\infty}\ \bigcup_{a\in\mathcal P^\ell}
 \bigl(\{a\}\times D_r\bigr)
\]
we define
\[
 (a,u)\sim(b,v)\quad\Longleftrightarrow\quad d_{ab}(u,v)=0.
\]
For $u,v,w\in\overline D_r$, \eqref{convergence} gives
$d_{aa}(u,u)=0$ and $d_{ab}(u,v)=d_{ba}(v,u)$. Letting
$j\rightarrow\infty$ in the triangle inequality for $d_j$, we obtain
\begin{equation}\label{triangle}
  d_{ac}(u,w)=\lim_{j\rightarrow\infty}d^j_{ac}(u,w)
  \leq\lim_{j\rightarrow\infty}\big(d^j_{ab}(u,v)+d^j_{bc}(v,w)\big)
  =d_{ab}(u,v)+d_{bc}(v,w),
\end{equation}
which proves that $\sim$ is an equivalence relation. Denote by $N$ the set of
equivalence classes and set $\psi_a(u)=[a,u]$. If
$(a,u)\sim(a',u')$ and $(b,v)\sim(b',v')$, then by \eqref{triangle},
\[
  |d_{ab}(u,v)-d_{a'b'}(u',v')|
  \leq d_{aa'}(u,u')+d_{bb'}(v,v')=0,
\]
so $d_*(\psi_a(u),\psi_b(v))=d_{ab}(u,v)$ defines a metric on $N$.

The following lemma gives a smooth structure on $N$ and determines
how the changes of coordinates for the immersions $F_j$ converge.

\begin{lemma}\label{atlas}
The maps $\psi_a:D_r\to N$ form a smooth atlas on $(N,d_*)$,
and $N$ is a connected $n$-dimensional manifold without boundary.
The relations
\[
 X\circ\psi_a=X_a,\qquad \nu\circ\psi_a=N_a\quad\text{on }D_r
\]
define a smooth immersion $X:N\to\R^{n+1}$ and a global unit normal
$\nu$ for which each chart $\psi_a$ is positive. Moreover,
\begin{equation}\label{bi}
  |u-v|\leq d_*(\psi_a(u),\psi_a(v))\leq2|u-v|,\qquad u,v\in D_r.
\end{equation}

If $d_{ab}(0,0)\geq5r$, then, for all sufficiently large $j$,
\begin{equation}\label{separate}
 d_{ab}(u,v)\geq r,\qquad d^j_{ab}(u,v)\geq r/2,\qquad u,v\in\overline D_r.
\end{equation}
If $d_{ab}(0,0)<5r$, then $T^j_{ba}=\psi_{j,b}^{-1}\circ\psi_{j,a}$
maps $\overline D_r$ into $D_{7r}$ for all sufficiently large $j$, and
\begin{equation}\label{transition}
  \begin{aligned}
    T^j_{ba}(u)&=E_{j,b}^T(X_{j,a}(u)-b_{j,b}),\qquad
    T_{ba}(u):=E_b^T(X_a(u)-b_b),\\
    T^j_{ba}&\rightarrow T_{ba}\quad\text{in }C^1(\overline D_r)
    \quad\text{as }j\rightarrow\infty.
  \end{aligned}
\end{equation}
In this case, for $u,v\in D_r$,
\begin{equation}\label{identify}
  \psi_a(u)=\psi_b(v)\quad\Longleftrightarrow\quad d_{ab}(u,v)=0
  \quad\Longleftrightarrow\quad T_{ba}(u)=v.
\end{equation}
\end{lemma}

\begin{proof}
By \eqref{distance} and \eqref{convergence}, we have
\[
 |u-v|\leq\lim_{j\to\infty}d^j_{aa}(u,v)=d_{aa}(u,v)\leq2|u-v|,
 \qquad u,v\in\overline D_r,
\]
which gives \eqref{bi} and shows that $\psi_a$ is a homeomorphism
onto its image.

If $d_{ab}(0,0)\geq5r$, then by \eqref{triangle}, \eqref{distance}
and the uniform convergence in \eqref{convergence}, we have, for
all sufficiently large $j$ and all $u,v\in\overline D_r$,
\[
  \begin{aligned}
    d_{ab}(u,v)&\geq d_{ab}(0,0)-d_{aa}(0,u)-d_{bb}(v,0)
       \geq5r-2|u|-2|v|\geq r,\\
    d^j_{ab}(u,v)&\geq d_{ab}(u,v)
      -\|d^j_{ab}-d_{ab}\|_{C^0(\overline D_r\times\overline D_r)}
       \geq r/2.
  \end{aligned}
\]

Suppose now that $d_{ab}(0,0)<5r$. By \eqref{distance} and
\eqref{convergence}, for all sufficiently large $j$ and all $u\in\overline D_r$,
\[
  d_j(\psi_{j,a}(u),x_{j,b})\leq2|u|+d^j_{ab}(0,0)<7r<R_0.
\]
Thus $B_{M_j}(x_{j,b},7r)\subset\psi_{j,b}(D_{7r})$ by
\eqref{distance}, and $T^j_{ba}$ is defined on $\overline D_r$
with values in $D_{7r}$. Substituting
$T^j_{ba}(u)$ into \eqref{graphs} for $X_{j,b}$ and using
$X_{j,a}=X_{j,b}\circ T^j_{ba}$, we obtain
\[
  X_{j,a}(u)-b_{j,b}
  =E_{j,b}T^j_{ba}(u)+h_{j,b}(T^j_{ba}(u))e_{j,b}.
\]
Multiplying by $E_{j,b}^T$ and using $E_{j,b}^TE_{j,b}=I$ and
$E_{j,b}^Te_{j,b}=0$ gives $T^j_{ba}=E_{j,b}^T(X_{j,a}-b_{j,b})$,
so that \eqref{transition} follows from \eqref{convergence}.
In the chart $\psi_{j,b}$, it follows from \eqref{distance} that,
for $u,v\in\overline D_r$,
\[
  |T^j_{ba}(u)-v|\leq d^j_{ab}(u,v)
  =d_j(\psi_{j,b}(T^j_{ba}(u)),\psi_{j,b}(v))\leq2|T^j_{ba}(u)-v|.
\]
Letting $j\rightarrow\infty$ and using \eqref{convergence} and
\eqref{transition}, we obtain
\begin{equation}\label{compare}
  |T_{ba}(u)-v|\leq d_{ab}(u,v)\leq2|T_{ba}(u)-v|.
\end{equation}
For $u,v\in D_r$, we have $\psi_a(u)=\psi_b(v)$ if and only if
$d_{ab}(u,v)=0$, which together with \eqref{compare} proves~\eqref{identify}.

Now fix $u\in D_r$ and let $q=\psi_b(v)$ be any point of
$B_{d_*}(\psi_a(u),r-|u|)$, where $v\in D_r$. Since
$d_{ab}(u,v)=d_*(\psi_a(u),q)<r-|u|\leq r$, \eqref{separate}
gives $d_{ab}(0,0)<5r$. Interchanging $a$ and $b$
in \eqref{compare},~we~obtain
\[
  |T_{ab}(v)|\leq |u|+|T_{ab}(v)-u|
  \leq |u|+d_{ba}(v,u)<r.
\]
It follows from \eqref{identify} that
$q=\psi_a(T_{ab}(v))\in\psi_a(D_r)$.
Since $u\in D_r$ and $q\in B_{d_*}(\psi_a(u),r-|u|)$ were arbitrary,
$\psi_a(D_r)$ is open in $N$.

If $\psi_a(D_r)\cap\psi_b(D_r)\ne\varnothing$, then $d_{ab}(0,0)<5r$ by \eqref{separate}. It follows from \eqref{identify} that
\[
 \begin{aligned}
 \psi_a^{-1}\bigl(\psi_a(D_r)\cap\psi_b(D_r)\bigr)
 &=\{u\in D_r:T_{ba}(u)\in D_r\},\\
 (\psi_b^{-1}\circ\psi_a)(u)&=T_{ba}(u)
 \quad\text{for }u\in D_r\text{ with }T_{ba}(u)\in D_r.
 \end{aligned}
\]
Since $X_a$ and $X_b$ are smooth, \eqref{transition} applied to
$(a,b)$ and $(b,a)$ shows that both changes of coordinates are smooth.
As $d_*$ is a metric, $N$ is Hausdorff. Moreover, each $\psi_a$ is
a homeomorphism onto an open subset of $N$, and these subsets cover $N$. Hence
\[
 \left\{\psi_a(D_s(u)):\ a\in\bigcup_{\ell\geq0}\mathcal P^\ell,\
 u\in\mathbb Q^n,\ s\in\mathbb Q,\ s>0,\ |u|+s<r\right\}
\]
is a countable basis for the topology of $N$. Thus $N$ is a smooth manifold without boundary.

For $p\in \mathcal P$, the choice $x_{j,ap}=\psi_{j,a}(p)$ gives
\[
  d_*(\psi_a(p),\psi_{ap}(0))
  =\lim_{j\rightarrow\infty}d_j(\psi_{j,a}(p),x_{j,ap})=0,
\]
and hence $\psi_{ap}(0)=\psi_a(p)\in\psi_a(D_r)\cap\psi_{ap}(D_r)$.
Since each $\psi_a(D_r)$ is connected, induction on $|a|$ shows
that every $\psi_a(D_r)$ lies in the connected component of
$\psi_\varnothing(0)$, proving that $N$ is connected.

For $d_{ab}(0,0)<5r$ and $u\in\overline D_r$, we have $|T_{ba}^j(u)|<7r$ for all sufficiently large $j$, and hence $|T_{ba}(u)|\leq7r<R_0$. It follows from
\eqref{convergence}, \eqref{normallimit} and \eqref{transition} that
\[
 \begin{aligned}
 X_a(u)&=\lim_{j\to\infty}X_{j,b}(T_{ba}^j(u))=X_b(T_{ba}(u)),\\
 N_a(u)&=\lim_{j\to\infty}\nu_j(\psi_{j,b}(T^j_{ba}(u)))=N_b(T_{ba}(u)).
 \end{aligned}
\]
If $\psi_a(u)=\psi_b(v)$ with $u,v\in D_r$, then \eqref{identify} gives
\[
 X_a(u)=X_b(v),\qquad N_a(u)=N_b(v).
\]
Consequently, $X(\psi_a(u))=X_a(u)$ and $\nu(\psi_a(u))=N_a(u)$ define smooth maps on $N$.
Since $E_a^TDX_a=I$ on $D_r$ for every $a$, $X$ is an immersion.
Using $\nu\circ\psi_a=N_a$ and \eqref{normallimit}, we obtain
\[
  W(DX_a)=e_a-E_aDh_a=\sqrt{1+|Dh_a|^2}\,\nu\circ\psi_a
  \quad\text{on } D_r,
\]
which shows that $\nu$ is a global unit normal to $X$.

Since $\Phi_0$ need not be even, it is important that $\det DT_{ba}(u)>0$ whenever $u,T_{ba}(u)\in D_r$.
In fact, differentiating
$X_a=X_b\circ T_{ba}$ and using the definition of $W$ gives
\[
  DX_a=(DX_b\circ T_{ba})DT_{ba},\qquad
  W(DX_a)=(\det DT_{ba})\,W(DX_b)\circ T_{ba}.
\]
Taking the scalar product with $N_a=N_b\circ T_{ba}$, we obtain
\begin{equation}\label{orient}
  \det DT_{ba}=\frac{|W(DX_a)|}{|W(DX_b)\circ T_{ba}|}
  =\frac{\sqrt{1+|Dh_a|^2}}{\sqrt{1+|Dh_b\circ T_{ba}|^2}}>0.
\end{equation}
This completes the proof.
\end{proof}

Let $o=\psi_\varnothing(0)$ and let $d_g$ be the distance associated
with the Riemannian metric $g$ induced by $X$.
We shall use \eqref{represent} both to prove the completeness
of $(N,d_g)$ and to locate the limits of the points~in~\eqref{marked}.

\begin{lemma}\label{complete}
The metric space $(N,d_g)$ is complete and there exist $y,z\in N$
such that $|\nu(y)-\nu(z)|\geq1/20$, so that $X$ is nonflat.
\end{lemma}

\begin{proof}
\addtolength{\abovedisplayskip}{0pt minus 1pt}
\addtolength{\belowdisplayskip}{0pt minus 1pt}
To prove that $(N,d_g)$ is complete, we first show that
\[
  \overline B_{d_*}(o,K):=\{q\in N:d_*(o,q)\leq K\}
\]
is compact for every $K>0$ and then compare $d_*$ with $d_g$.
Now fix $q=\psi_b(v)\in\overline B_{d_*}(o,K)$ and observe that
by \eqref{convergence},
\[
  d_j(o_j,\psi_{j,b}(v))=d^j_{\varnothing b}(0,v)
  \rightarrow d_{\varnothing b}(0,v)=d_*(o,q)\leq K
  \quad\text{as }j\rightarrow\infty.
\]
Thus $\psi_{j,b}(v)\in B_{M_j}(o_j,K+1)$ for all sufficiently large $j$,
and \eqref{represent} with $K$ replaced by $K+1$ gives a subsequence
such that
\[
  \psi_{j,b}(v)=\psi_{j,a}(u_j),\qquad |a|\leq m_{K+1},\qquad
  u_j\rightarrow u\in\overline D_{r/8}\quad\text{as }j\rightarrow\infty.
\]
By \eqref{convergence} and \eqref{distance}, we obtain
\[
  \begin{aligned}
    d_*(\psi_a(u),q)
    &=d_{ab}(u,v)=\lim_{j\rightarrow\infty}d_j(\psi_{j,a}(u),\psi_{j,b}(v))\\
    &=\lim_{j\rightarrow\infty}d_j(\psi_{j,a}(u),\psi_{j,a}(u_j))
      \leq\lim_{j\rightarrow\infty}2|u-u_j|=0.
  \end{aligned}
\]
Since $d_*$ is a metric, we have $q=\psi_a(u)$ with
$|a|\leq m_{K+1}$ and $u\in\overline D_{r/8}$.
Although the subsequence and the index $a$ may depend on $q$,
$m_{K+1}$ depends only on $K$, so that
\[
  \overline B_{d_*}(o,K)\subset
  \bigcup_{|a|\leq m_{K+1}}\psi_a(\overline D_{r/8}).
\]
By \eqref{bi}, each $\psi_a(\overline D_{r/8})$ is compact, and
there are only finitely many $a$ with $|a|\leq m_{K+1}$.
It follows that $\overline B_{d_*}(o,K)$ is compact as a closed
subset of a compact set. Since every $d_*$-Cauchy sequence lies in
some $\overline B_{d_*}(o,K)$, $(N,d_*)$ is complete.

\begin{samepage}
To prove that $d_*\leq d_g$ on $N\times N$, let
$\gamma:[0,1]\to D_r$ be a piecewise smooth curve.
Using $\psi_{j,a}\circ\gamma$ in the
definition of $d_j$ and the uniform convergence of $d^j_{aa}$
and $DX_{j,a}$ in \eqref{convergence}, we obtain
\begin{equation}\label{curve}
  \begin{aligned}
    d_*(\psi_a(\gamma(0)),\psi_a(\gamma(1)))
    &=\lim_{j\rightarrow\infty}d^j_{aa}(\gamma(0),\gamma(1))\\
    &\leq\lim_{j\rightarrow\infty}\int_0^1
        |DX_{j,a}(\gamma(t))\dot\gamma(t)|\,dt\\
    &=\int_0^1|DX_a(\gamma(t))\dot\gamma(t)|\,dt.
  \end{aligned}
\end{equation}
\end{samepage}
For a piecewise smooth curve $\sigma:[0,1]\to N$ joining $p$ to $q$,
choose $0=t_0<t_1<\cdots<t_m=1$ such that
$\sigma([t_{\ell-1},t_\ell])\subset\psi_{a_\ell}(D_r)$ for $1\leq\ell\leq m$.
Applying \eqref{curve} to $\psi_{a_\ell}^{-1}\circ\sigma$ on
$[t_{\ell-1},t_\ell]$ and summing over~$\ell$~gives
\[
  d_*(p,q)\leq\sum_{\ell=1}^m d_*(\sigma(t_{\ell-1}),\sigma(t_\ell))
  \leq\sum_{\ell=1}^m\int_{t_{\ell-1}}^{t_\ell}
  |(X\circ\sigma)'(t)|\,dt=\operatorname{length}_g(\sigma).
\]
Taking the infimum over all piecewise smooth curves joining $p$ to $q$,
we obtain $d_*(p,q)\leq d_g(p,q)$ for all $p,q\in N$.

On the other hand, since $|Dh_a|\leq1$, for $w\in D_r$ and
$\xi\in\R^n$ we have
\[
  |DX_a(w)\xi|^2=|\xi|^2+|Dh_a(w)\cdot\xi|^2\leq2|\xi|^2.
\]
Integrating along the segment joining $u,v\in D_r$ and using
\eqref{bi}, we obtain
\[
  \begin{aligned}
    d_g(\psi_a(u),\psi_a(v))
    &\leq\int_0^1|DX_a(u+t(v-u))(v-u)|\,dt\\
    &\leq\sqrt{2}|u-v|\leq\sqrt{2}\,d_*(\psi_a(u),\psi_a(v)).
  \end{aligned}
\]
For any Cauchy sequence $(q_k)$ in $(N,d_g)$, we have
\[
  d_*(q_k,q_\ell)\leq d_g(q_k,q_\ell)\rightarrow0
  \quad\text{as }k,\ell\rightarrow\infty.
\]
By the completeness of $(N,d_*)$, there exist $a$ and $u\in D_r$ such that $d_*(q_k,\psi_a(u))\to0$ as $k\to\infty$. Since $\psi_a(D_r)$ is open in $(N,d_*)$, we have $q_k\in\psi_a(D_r)$ for all sufficiently large $k$, and hence
\[
 d_g(q_k,\psi_a(u))\leq\sqrt2\,d_*(q_k,\psi_a(u))\to0
 \quad\text{as }k\to\infty,
\]
which proves that $(N,d_g)$ is complete.

Since $y_j,z_j\in B_{M_j}(o_j,2)$ by \eqref{marked}, we may apply
\eqref{represent} with $K=2$ first to $y_j$ and then to $z_j$ to
obtain, along a common subsequence,
\[
  y_j=\psi_{j,a}(u_j),\qquad z_j=\psi_{j,b}(v_j),\qquad
  (u_j,v_j)\rightarrow(u,v)\in\overline D_{r/8}\times\overline D_{r/8}
  \quad\text{as }j\rightarrow\infty.
\]
For $y=\psi_a(u)$ and $z=\psi_b(v)$, the uniform convergence in
\eqref{normallimit} on $\overline D_{R_0}$ and \eqref{marked} give
\[
  |\nu(y)-\nu(z)|=|N_a(u)-N_b(v)|
  =\lim_{j\rightarrow\infty}|\nu_j(y_j)-\nu_j(z_j)|\geq1/20,
\]
so that $X$ is nonflat.
This completes the proof.
\end{proof}

To pass to the limit in the stability inequality, we decompose a
compactly supported variation field on $N$ into a sum of fields
supported in individual charts and transfer each of them to $M_j$.
For the mixed second variations, we shall use \eqref{transition}
together with the formulas in Subsection~\ref{localcoordinates}.

\begin{lemma}\label{fields}
Let $V\in C_c^\infty(N,\R^{n+1})$. There exist a finite set $J$ of indices, fields $V_a\in C_c^\infty(\psi_a(D_r),\R^{n+1})$ with $V=\sum_{a\in J}V_a$ after extension by zero, and, for all sufficiently large $j$, fields $V_{j,a}\in C_c^\infty(U_j,\R^{n+1})$ such that, for every $a,b\in J$,
\begin{equation}\label{pairlimit}
 \begin{aligned}
 \delta A_{\Phi_j}(F_j)[V_{j,a}]&\to\delta A_{\Phi_0}(X)[V_a],\\
 \delta^2 A_{\Phi_j}(F_j)[V_{j,a},V_{j,b}]&\to\delta^2 A_{\Phi_0}(X)[V_a,V_b]
 \end{aligned}
 \quad\text{as }j\to\infty.
\end{equation}
\end{lemma}

\begin{proof}
\addtolength{\abovedisplayskip}{0pt minus 1pt}
\addtolength{\belowdisplayskip}{0pt minus 1pt}
By Lemmas~\ref{graph} and~\ref{atlas}, the charts $\psi_{j,a}$
and $\psi_a$ are positive. On the overlaps of the limit charts,
\eqref{orient} allows us to take $B=DT_{ba}$ in \eqref{covariance}.
To apply Lemma~\ref{variation} in a single chart, we first consider
$D^mL_{\Phi_j}(DX_{j,a})$ for $m=1,2$.
Set
$\mathcal K=\{P\in\R^{(n+1)\times n}:I\leq P^TP\leq2I\}$.
Since $|Dh_{j,a}|,|Dh_a|\leq1$, we~have
\[
  (DX_{j,a})^TDX_{j,a}=I+Dh_{j,a}\otimes Dh_{j,a}\leq2I,\qquad
  (DX_a)^TDX_a=I+Dh_a\otimes Dh_a\leq2I.
\]
Thus $DX_{j,a},DX_a\in\mathcal K$ and
$1\leq |W(P)|=\sqrt{\det(P^TP)}\leq2^{n/2}$ for $P\in\mathcal K$.
By the chain rule,
\[
  \begin{aligned}
    DL_{\Phi}(P)[H]&=D\Phi(W(P))[DW(P)[H]],\\
    D^2L_{\Phi}(P)[H,K]
    &=D^2\Phi(W(P))[DW(P)[H],DW(P)[K]]\\
    &\quad+D\Phi(W(P))[D^2W(P)[H,K]].
  \end{aligned}
\]
Since $W$ is a polynomial and $\mathcal K$ is compact, we deduce
from \eqref{annulus} with $\rho=1$ and $R=2^{n/2}$ that
\[
  \begin{aligned}
    \|L_{\Phi_j}-L_{\Phi_0}\|_{C^2(\mathcal K)}
    &\leq C(n)\|\Phi_j-\Phi_0\|_{C^2(\{1\leq|z|\leq2^{n/2}\})}\\
    &\leq C(n)d_2(\Phi_j,\Phi_0)\rightarrow0\quad\text{as }j\rightarrow\infty,
  \end{aligned}
\]
where $C(n)$ depends only on $n$ and may vary from line to line.
For $m=1,2$, \eqref{convergence} and the uniform continuity of
$D^mL_{\Phi_0}$ on $\mathcal K$ give
\begin{equation}\label{coef}
  \begin{aligned}
  &\|D^mL_{\Phi_j}(DX_{j,a})-D^mL_{\Phi_0}(DX_a)\|_{L^\infty(D_r)}\\
  &\leq\|D^m(L_{\Phi_j}-L_{\Phi_0})\|_{C^0(\mathcal K)}
    +\|D^mL_{\Phi_0}(DX_{j,a})-D^mL_{\Phi_0}(DX_a)\|_{L^\infty(D_r)}\\
  &\rightarrow0\quad\text{as }j\rightarrow\infty.
  \end{aligned}
\end{equation}

By the compactness of $\operatorname{supp}V$, we may choose a
finite set $J$ of indices and $\chi_a\in C_c^\infty(\psi_a(D_r))$,
$a\in J$, such that, after extension by zero to $N$,
$\sum_{a\in J}\chi_a=1$ on $\operatorname{supp}V$. Setting
\[
  V_a=\chi_a V,\qquad v_a=V_a\circ\psi_a,\qquad a\in J,
\]
we obtain $V=\sum_{a\in J}V_a$ with $v_a\in C_c^\infty(D_r,\R^{n+1})$.
Extending $v_a$ by zero to $\R^n$, we define, for all sufficiently large $j$,
\[
  V_{j,a}(q)=
  \begin{cases}
    v_a(\psi_{j,a}^{-1}(q)),&q\in\psi_{j,a}(D_r),\\
    0,&q\notin\psi_{j,a}(D_r),
  \end{cases}
 \quad a\in J.
\]
Since $\operatorname{supp}v_a\Subset D_r$, $V_{j,a}$ is smooth and
\[
 \operatorname{supp}V_{j,a}=\psi_{j,a}(\operatorname{supp}v_a)
 \Subset\psi_{j,a}(D_r)\subset U_j.
\]

As $V_{j,a}\circ\psi_{j,a}=v_a$ and $\operatorname{supp}v_a\Subset D_r$,
it suffices, by \eqref{coef} and Lemma~\ref{variation},
to~prove~that,~for~$a,b\in J$,
\begin{equation}\label{transport}
  V_{j,b}\circ\psi_{j,a}\rightarrow V_b\circ\psi_a
  \quad\text{in }C^1_{\rm loc}(D_r)\quad\text{as }j\rightarrow\infty.
\end{equation}
\begin{samepage}
If $d_{ab}(0,0)\geq5r$, it follows from \eqref{separate} that,
for all sufficiently large $j$,
\[
  \psi_a(D_r)\cap\psi_b(D_r)=\varnothing,\qquad
  \psi_{j,a}(D_r)\cap\psi_{j,b}(D_r)=\varnothing,
\]
so that $V_{j,b}\circ\psi_{j,a}=V_b\circ\psi_a=0$ in $D_r$.
\end{samepage}
If $d_{ab}(0,0)<5r$, then, for all sufficiently large $j$, we have
$\psi_{j,a}=\psi_{j,b}\circ T^j_{ba}$ on $\overline D_r$ and
$T^j_{ba}(\overline D_r)\subset D_{7r}$. The injectivity of
$\psi_{j,b}$ on $D_{2R_0}$ and \eqref{identify} imply, for $u\in D_r$,
\[
  \begin{aligned}
    \psi_{j,a}(u)\in\psi_{j,b}(D_r)&\quad\Longleftrightarrow\quad T^j_{ba}(u)\in D_r,\\
    \psi_a(u)\in\psi_b(D_r)&\quad\Longleftrightarrow\quad T_{ba}(u)\in D_r.
  \end{aligned}
\]
Since $\operatorname{supp}v_b\Subset D_r$, the extension of $v_b$
by zero is smooth on $\R^n$, with $v_b=0$ and $Dv_b=0$ in a
neighborhood of $\partial D_r$. It follows from \eqref{transition}
and the chain rule that, uniformly on compact subsets of $D_r$
as $j\rightarrow\infty$,
\[
  \begin{aligned}
    V_{j,b}\circ\psi_{j,a}&=v_b\circ T^j_{ba}
    \rightarrow v_b\circ T_{ba}=V_b\circ\psi_a,\\
    D(V_{j,b}\circ\psi_{j,a})&=(Dv_b\circ T^j_{ba})DT^j_{ba}
    \rightarrow (Dv_b\circ T_{ba})DT_{ba}=D(V_b\circ\psi_a),
  \end{aligned}
\]
which proves \eqref{transport}.

For $a,b\in J$, we may now apply the last assertion of
Lemma~\ref{variation} in the charts $\psi_{j,a}$ and $\psi_a$, since
$\operatorname{supp}V_{j,a}\subset\psi_{j,a}(D_r)$ and
$\operatorname{supp}V_a\subset\psi_a(D_r)$.
As $\operatorname{supp}v_a\Subset D_r$, it follows from \eqref{transport}
that $D(V_{j,b}\circ\psi_{j,a})\rightarrow D(V_b\circ\psi_a)$ uniformly
on $\operatorname{supp}v_a$ as $j\rightarrow\infty$.
Recalling that $V_{j,a}\circ\psi_{j,a}=V_a\circ\psi_a=v_a$ and
$Dv_a=0$ outside $\operatorname{supp}v_a$, we deduce from \eqref{coef} that
\[
  \begin{aligned}
    &\lim_{j\rightarrow\infty}\delta A_{\Phi_j}(F_j)[V_{j,a}]\\
    &\quad=\lim_{j\rightarrow\infty}\int_{D_r}DL_{\Phi_j}(DX_{j,a})[Dv_a]\,du
      =\int_{D_r}DL_{\Phi_0}(DX_a)[Dv_a]\,du=\delta A_{\Phi_0}(X)[V_a],\\
    &\lim_{j\rightarrow\infty}\delta^2A_{\Phi_j}(F_j)[V_{j,a},V_{j,b}]\\
    &\quad=\lim_{j\rightarrow\infty}\int_{D_r}D^2L_{\Phi_j}(DX_{j,a})
        [Dv_a,D(V_{j,b}\circ\psi_{j,a})]\,du\\
    &\quad=\int_{D_r}D^2L_{\Phi_0}(DX_a)[Dv_a,D(V_b\circ\psi_a)]\,du
      =\delta^2A_{\Phi_0}(X)[V_a,V_b].
  \end{aligned}
\]
This completes the proof.
\end{proof}

We are now in a position to prove Proposition~\ref{blow}.\par\nopagebreak
\begin{proof}[Proof of Proposition~\ref{blow}]
By Lemmas~\ref{rescale}--\ref{complete}, there exist a connected
manifold $N^n$ without boundary, a complete smooth immersion
$X:N\to\R^{n+1}$ and a global unit normal $\nu$ such that
$|\nu(y)-\nu(z)|\geq1/20$ for some $y,z\in N$. It remains to prove
that $(X,\nu)$ is $\Phi_0$-stable on $N$.

Given $V\in C_c^\infty(N,\R^{n+1})$, take $J$, $V_a$ and $V_{j,a}$
as in Lemma~\ref{fields} and set $V_j=\sum_{a\in J}V_{j,a}$.
Since $\operatorname{supp}V_j\Subset U_j$, we may take $F_j+tV_j$
as a variation of $F_j$ in $U_j$. By the $\Phi_j$-stability of
$(F_j,\nu_j)$ in $U_j$ and Lemma~\ref{variation}, we have
\begin{equation}\label{sumvar}
  \begin{aligned}
    0&=\delta A_{\Phi_j}(F_j)[V_j]
      =\sum_{a\in J}\delta A_{\Phi_j}(F_j)[V_{j,a}],\\
    0&\leq\delta^2A_{\Phi_j}(F_j)[V_j,V_j]
      =\sum_{a,b\in J}\delta^2A_{\Phi_j}(F_j)[V_{j,a},V_{j,b}].
  \end{aligned}
\end{equation}
As $J$ is finite and $V=\sum_{a\in J}V_a$, we may let $j\to\infty$
in \eqref{sumvar} and use \eqref{pairlimit} and Lemma~\ref{variation}
to obtain
\begin{equation}\label{limitvar}
  \begin{aligned}
    \delta A_{\Phi_0}(X)[V]&=\sum_{a\in J}\delta A_{\Phi_0}(X)[V_a]=0,\\
    \delta^2A_{\Phi_0}(X)[V,V]&=\sum_{a,b\in J}\delta^2A_{\Phi_0}(X)[V_a,V_b]\geq0.
  \end{aligned}
\end{equation}

Finally, for any open set $U\Subset N$, let $X_t$ be a smooth
variation of $X$ supported in a compact subset of $U$. Since
$\dot X_0,\ddot X_0\in C_c^\infty(U,\R^{n+1})$, the chain rule
and \eqref{limitvar} give
\[
  \begin{aligned}
  \left.\frac{d}{dt}A_{\Phi_0}(X_t;U)\right|_{t=0}
    &=\delta A_{\Phi_0}(X)[\dot X_0]=0,\\
  \left.\frac{d^2}{dt^2}A_{\Phi_0}(X_t;U)\right|_{t=0}
    &=\delta^2A_{\Phi_0}(X)[\dot X_0,\dot X_0]+\delta A_{\Phi_0}(X)[\ddot X_0]\\
    &=\delta^2A_{\Phi_0}(X)[\dot X_0,\dot X_0]\geq0,
  \end{aligned}
\]
which proves that $(X,\nu)$ is $\Phi_0$-stable on $N$.
This completes the proof.
\end{proof}

\section{Proof of Theorem~\ref{main}}\label{openness}

In this section, we use Proposition~\ref{blow} to establish \eqref{cap}
and then apply \eqref{holder} to the resulting local graphs to
obtain \eqref{decay}.\par\nopagebreak
\begin{proof}[Proof of Theorem~\ref{main}]
To prove that \textup{(i)} implies \textup{(ii)}, let $\Phi_0\in\B_n$
and choose $\eta=\eta(n,\Phi_0)>0$ as in Lemma~\ref{ellipticity}.
We claim that there exist $c\in(0,1)$ and
$\varepsilon\in(0,\eta)$, depending only on $n$ and $\Phi_0$,
such that if $\Phi\in\I_n$,
$d_2(\Phi,\Phi_0)<\varepsilon$ and $(F,\nu)$ is $\Phi$-stable
in $B_M(p,R)\Subset M^\circ$, then
\begin{equation}\label{cap}
  \diam\nu(B_M(p,cR))<1/10.
\end{equation}

If no such $c$ and $\varepsilon$ exist, then, for each $j\geq2$,
taking $c=1/j$ and $\varepsilon=\min\{\eta/2,1/j\}$ gives
$\Phi_j\in\I_n$ and a smooth two-sided immersion
$\widehat F_j:M_j^n\to\R^{n+1}$ with a global unit normal $\nu_j$
such that $(\widehat F_j,\nu_j)$ is $\Phi_j$-stable in an
intrinsic ball $\widehat B_{M_j}(p_j,R_j)\Subset M_j^\circ$ and
\[
  d_2(\Phi_j,\Phi_0)<\min\{\eta/2,1/j\},\qquad
  \diam\nu_j(\widehat B_{M_j}(p_j,R_j/j))\geq1/10.
\]
Since $d_2(\Phi_j,\Phi_0)\rightarrow0$ as $j\rightarrow\infty$ and
\eqref{failure} holds, Proposition~\ref{blow} gives a connected
manifold $N^n$ without boundary and a complete smooth two-sided immersion
$X:N\to\R^{n+1}$ with a global unit normal $\nu$ such that $(X,\nu)$
is $\Phi_0$-stable on $N$ and $|\nu(y)-\nu(z)|\geq1/20$ for
some $y,z\in N$.
On the other hand, \textup{(i)} implies that $X(N)$ is an affine
hyperplane. Since $dX_q$ has rank $n$ for every $q\in N$,~we~have
\[
  \nu(q)^\perp=dX_q(T_qN)=dX_y(T_yN)=\nu(y)^\perp,\qquad
  \nu(q)\in\{\nu(y),-\nu(y)\}.
\]
As $N$ is connected and $\nu$ is continuous, $\nu(z)=\nu(y)$,
contrary to $|\nu(y)-\nu(z)|\geq1/20$.

To deduce \textup{(ii)} from \eqref{cap}, fix $\Phi\in\I_n$ with
$d_2(\Phi,\Phi_0)<\varepsilon$ and suppose that $(F,\nu)$ is
$\Phi$-stable in $B_M(p,R)\Subset M^\circ$.
With $a=cR/4$ and $e=\nu(p)$, the inequality $3a<cR<R$
ensures that $B_M(p,3a)\Subset M^\circ$, and \eqref{cap} gives
\[
  |\nu(x)-e|\leq\diam\nu(B_M(p,cR))<1/10,\qquad x\in B_M(p,3a).
\]
Choosing a linear isometry $E:\R^n\to e^\perp$ with $W(E)=e$ and
applying Lemma~\ref{graph} at $p$, we obtain a positive chart
$\psi:D_a\to M$ with $\psi(0)=p$ and a function $h\in C^\infty(D_a)$
such that
\[
  F\circ\psi(u)=F(p)+Eu+h(u)e,\qquad |Dh(u)|<1,\qquad u\in D_a.
\]

By \eqref{distance}, $d_M(p,\psi(u))\leq2|u|<2a<R$ for $u\in D_a$,
so $\psi(D_a)\subset B_M(p,R)$. Since $\psi$ is positive and
$(F,\nu)$ is $\Phi$-stable in $B_M(p,R)$, Lemma~\ref{chart}
implies that $F\circ\psi$ is $\Phi$-stationary in $D_a$.
Applying Lemma~\ref{estimate} with $|Dh|<1$ in $D_a$ and
$d_2(\Phi,\Phi_0)<\varepsilon<\eta$, we obtain \eqref{holder}, where
$C=C_0>0$ and $\beta\in(0,1)$ depend only on $n$ and $\Phi_0$
by the choice of $\lambda$ and $\Lambda$ in \eqref{common}.

Let $0<s\leq a/2$ and $x,y\in B_M(p,s)$. By \eqref{distance},
we may set $u=\psi^{-1}(x)$ and $v=\psi^{-1}(y)$, with
$u,v\in D_s\subseteq D_{a/2}$.
To estimate $|\nu(x)-\nu(y)|$ in terms of $|Dh(u)-Dh(v)|$, we
observe that for $z,w\in\R^{n+1}$ with $|z|,|w|\geq1$,
\begin{equation}\label{unitvectors}
  \left|\frac{z}{|z|}-\frac{w}{|w|}\right|^2
  =\frac{|z-w|^2-(|z|-|w|)^2}{|z|\,|w|}\leq |z-w|^2.
\end{equation}
Since $|e-EDh|^2=1+|Dh|^2\geq1$ in $D_a$, we may take
$z=e-EDh(u)$ and $w=e-EDh(v)$ in \eqref{unitvectors}.
It follows from \eqref{normal}, \eqref{holder} and
$|u-v|\leq |u|+|v|<2s$ that
\[
  \begin{aligned}
    |\nu(x)-\nu(y)|
    &=\left|\frac{e-EDh(u)}{\sqrt{1+|Dh(u)|^2}}
      -\frac{e-EDh(v)}{\sqrt{1+|Dh(v)|^2}}\right|\\
    &\leq |E(Dh(u)-Dh(v))|=|Dh(u)-Dh(v)|\\
    &\leq [Dh]_{C^{0,\beta}(D_{a/2})}|u-v|^\beta
    \leq C_0 a^{-\beta}\|Dh\|_{L^\infty(D_a)}(2s)^\beta.
  \end{aligned}
\]
Taking the supremum over $x,y\in B_M(p,s)$ and using
$\|Dh\|_{L^\infty(D_a)}\leq1$ and $a=cR/4$, we obtain
\[
  \diam\nu(B_M(p,s))=\sup_{x,y\in B_M(p,s)}|\nu(x)-\nu(y)|
  \leq C_0\left(\frac{2s}{a}\right)^\beta
  =C_0\left(\frac{8}{c}\right)^\beta\left(\frac{s}{R}\right)^\beta.
\]
For $a/2<s\leq R$, we have $s/R>c/8$ and $|\nu|=1$, so that
\[
  \diam\nu(B_M(p,s))\leq2
  \leq2\left(\frac{8}{c}\right)^\beta\left(\frac{s}{R}\right)^\beta.
\]
Taking $C=(8/c)^\beta\max\{C_0,2\}$ gives \eqref{decay} for
$0<s\leq R$. Since $\varepsilon$, $C$ and $\beta$
depend only on $n$ and $\Phi_0$, this proves \textup{(ii)}.

To prove that \textup{(ii)} implies \textup{(iii)}, fix
$\varepsilon$, $C$ and $\beta$ as in \textup{(ii)}.
For $\Phi\in\I_n$ with $d_2(\Phi,\Phi_0)<\varepsilon$, consider
a smooth two-sided immersion $F:M^n\to\R^{n+1}$ with a global unit
normal $\nu$. Suppose that $M$ is connected, complete in the induced
metric and without boundary, and that $(F,\nu)$ is $\Phi$-stable on $M$.

For $p,x\in M$, set $e=\nu(p)$ and fix $s>d_M(p,x)$.
By the Hopf--Rinow theorem, $B_M(p,R)\Subset M$ for every $R>s$,
so that \eqref{decay} yields
\[
  |\nu(x)-e|\leq\diam\nu(B_M(p,s))\leq C\left(\frac{s}{R}\right)^\beta
  \rightarrow0\quad\text{as }R\rightarrow\infty.
\]
It follows that $\nu=e$ on $M$ and hence $dF_q(T_qM)=e^\perp$ for
every $q\in M$.

Since $M$ is connected, for each $x\in M$ we may choose a piecewise
smooth curve $\gamma:[0,1]\to M$ joining $p$ to $x$. Integrating
along $\gamma$, we obtain
\begin{equation}\label{planeheight}
  \langle F(x)-F(p),e\rangle
  =\int_0^1\langle dF_{\gamma(t)}(\dot\gamma(t)),e\rangle\,dt=0,
\end{equation}
which proves that $F(M)\subset F(p)+e^\perp$.

\begin{samepage}
To prove that $F(p)+e^\perp\subset F(M)$, fix a linear isometry
$E:\R^n\to e^\perp$ with $W(E)=e$. Since $B_M(p,3a)\Subset M$ and $\nu=e$ on
$B_M(p,3a)$ for every $a>0$, Lemma~\ref{graph} at $p$ gives
a positive chart $\psi_a:D_a\to M$ with $\psi_a(0)=p$ and a function
$h_a\in C^\infty(D_a)$ such that
\[
  F\circ\psi_a(u)=F(p)+Eu+h_a(u)e,\qquad u\in D_a.
\]
Substituting $x=\psi_a(u)$ into \eqref{planeheight}, we obtain
\[
  h_a(u)=\langle F\circ\psi_a(u)-F(p),e\rangle=0,\qquad u\in D_a.
\]
As $a>0$ is arbitrary, it follows that
\[
  F(p)+e^\perp
  =\bigcup_{a>0}\big(F(p)+E(D_a)\big)
  =\bigcup_{a>0}F(\psi_a(D_a))\subset F(M).
\]
\end{samepage}
Combining $F(p)+e^\perp\subset F(M)$ with \eqref{planeheight}
gives $F(M)=F(p)+e^\perp$ and hence $\Phi\in\B_n$.
Since $\Phi$ was arbitrary, we obtain
\begin{equation}\label{bernstein-neighborhood}
  \{\Phi\in\I_n:d_2(\Phi,\Phi_0)<\varepsilon\}\subset\B_n,
\end{equation}
which proves \textup{(iii)}.

Finally, \textup{(iii)} implies \textup{(i)} by the definition of an
interior point. Since \textup{(i)} implies \textup{(iii)}, every
$\Phi_0\in\B_n$ is an interior point of $\B_n$, and hence $\B_n$
is open in $(\I_n,d_2)$.
This completes the proof.
\end{proof}

\section{Proof of Corollary~\ref{area}}\label{perturbations}

In this section, we compute the first and second variations of
area to show that every $\Phi_{\rm E}$-stable immersion is a stable
minimal immersion. The classical stable Bernstein theorem then gives
$\Phi_{\rm E}\in\B_n$ for $2\leq n\leq6$, and we apply
Theorem~\ref{main} with $\Phi_0=\Phi_{\rm E}$.

We are now in a position to prove Corollary~\ref{area}.\par\nopagebreak
\begin{proof}[Proof of Corollary~\ref{area}]
For $2\leq n\leq6$, differentiating $D\Phi_{\rm E}(z)=z/|z|$ at
$\xi\in\Sphere^n$ gives
\[
  D^2\Phi_{\rm E}(\xi)[w,w]=|w|^2-\langle w,\xi\rangle^2=|w|^2,
  \qquad \xi\in\Sphere^n,\quad w\in\xi^\perp,
\]
so that $\Phi_{\rm E}\in\I_n$ with
$\lambda_{\Phi_{\rm E}}=\Lambda_{\Phi_{\rm E}}=1$.

Let $F:M^n\to\R^{n+1}$ be a smooth two-sided immersion with a
global unit normal $\nu$. Suppose that $M$ is connected, complete
in the induced metric and without boundary, and that $(F,\nu)$
is $\Phi_{\rm E}$-stable~on~$M$.

\begin{samepage}
To derive the stability inequality for $F$, we consider the normal variation $F_t=F+tf\nu$ with $f\in C_c^\infty(M)$.
At each $x\in M$, choose an orthonormal basis $e_1,\ldots,e_n$
of principal directions in $T_xM$ such that
$d\nu(e_i)=-\kappa_i\,dF(e_i)$. Let $A_M$ denote the second fundamental
form of $F$ with respect to $\nu$ and $H$ its trace, so that
$|A_M|^2=\sum_{i=1}^n\kappa_i^2$ and $H=\sum_{i=1}^n\kappa_i$.
Differentiating $F_t=F+tf\nu$ along~$e_i$,~we~obtain
\[
  \begin{aligned}
    dF_t(e_i)&=(1-tf\kappa_i)dF(e_i)+t e_i(f)\nu,\\
    \langle dF_t(e_i),dF_t(e_j)\rangle
    &=(1-tf\kappa_i)^2\delta_{ij}+t^2 e_i(f)e_j(f).
  \end{aligned}
\]
\end{samepage}
Since $f$ has compact support, $\|fA_M\|_{L^\infty(M)}<\infty$,
so we may take $\delta=(2+2\|fA_M\|_{L^\infty(M)})^{-1}$.
For $|t|\leq\delta$ and $1\leq i\leq n$, we have
$1-tf\kappa_i\geq1-|t|\|fA_M\|_{L^\infty(M)}\geq1/2$.
Hence, for $\xi=\sum_{i=1}^n\xi_i e_i\in T_xM$,
\[
  |dF_t(\xi)|^2
  =\sum_{i=1}^n(1-tf\kappa_i)^2\xi_i^2+t^2|df(\xi)|^2
  \geq\tfrac14|\xi|^2,
\]
which shows that $F_t$ is an immersion.

Factoring $1-tf\kappa_i$
from the $i$th row and column for each $i$ and applying
$\det(I+v\otimes v)=1+|v|^2$ with
$v_i=t e_i(f)/(1-tf\kappa_i)$ for $1\leq i\leq n$, we obtain
\begin{equation}\label{areadensity}
  \begin{aligned}
    \frac{d\mu_{F_t}}{d\mu_F}
    &=\left(\det\big[\langle dF_t(e_i),dF_t(e_j)\rangle\big]_{i,j=1}^n\right)^{1/2}\\
    &=\prod_{i=1}^n(1-tf\kappa_i)
    \left(1+t^2\sum_{i=1}^n\frac{|e_i(f)|^2}{(1-tf\kappa_i)^2}\right)^{1/2}.
  \end{aligned}
\end{equation}
Since $2\sum_{1\leq i<j\leq n}\kappa_i\kappa_j=H^2-|A_M|^2$,
differentiating \eqref{areadensity} at $t=0$ gives
\begin{equation}\label{areaderivatives}
  \begin{aligned}
    \left.\frac{d}{dt}\left(\frac{d\mu_{F_t}}{d\mu_F}\right)\right|_{t=0}
    &=-f\sum_{i=1}^n\kappa_i=-Hf,\\
    \left.\frac{d^2}{dt^2}\left(\frac{d\mu_{F_t}}{d\mu_F}\right)\right|_{t=0}
    &=2f^2\sum_{1\leq i<j\leq n}\kappa_i\kappa_j+\sum_{i=1}^n|e_i(f)|^2\\
    &=(H^2-|A_M|^2)f^2+|\nabla f|^2,
  \end{aligned}
\end{equation}
where $\nabla f$ is the gradient of $f$ with respect to the induced metric.

For any open set $U\Subset M$ containing $\operatorname{supp}f$,
it follows from \eqref{functional} and $\Phi_{\rm E}=1$ on~$\Sphere^n$~that
\[
  A_{\Phi_{\rm E}}(F_t;U)=\int_U\frac{d\mu_{F_t}}{d\mu_F}\,d\mu_F.
\]
\begin{samepage}
The first two $t$-derivatives of $d\mu_{F_t}/d\mu_F$ are continuous
on the compact set $\overline U\times[-\delta,\delta]$ and are zero
outside $\operatorname{supp}f$ since $F_t=F$ there. Differentiating
under the integral sign at $t=0$ and using \eqref{areaderivatives}
and the $\Phi_{\rm E}$-stability of $(F,\nu)$, we obtain
\begin{equation}\label{areavariations}
  \begin{aligned}
    0&=\left.\frac{d}{dt}A_{\Phi_{\rm E}}(F_t;U)\right|_{t=0}
      =-\int_M Hf\,d\mu_F,\\
    0&\leq\left.\frac{d^2}{dt^2}A_{\Phi_{\rm E}}(F_t;U)\right|_{t=0}
      =\int_M\big(|\nabla f|^2+(H^2-|A_M|^2)f^2\big)\,d\mu_F.
  \end{aligned}
\end{equation}
\end{samepage}
By \eqref{areavariations}, $\int_M Hf\,d\mu_F=0$ for every
$f\in C_c^\infty(M)$, so the fundamental lemma of the calculus of
variations gives $H=0$ on $M$. Substituting $H=0$ into the inequality
in \eqref{areavariations}, we obtain
\begin{equation}\label{euclidean}
  \int_M |A_M|^2f^2\,d\mu_F\leq\int_M|\nabla f|^2\,d\mu_F,
  \qquad f\in C_c^\infty(M).
\end{equation}

\begin{samepage}
To extend \eqref{euclidean} to $C_c^1(M)$, let $f\in C_c^1(M)$ and
choose an open set $U\Subset M$ containing $\operatorname{supp}f$.
By smooth approximation, there exist $f_j\in C_c^\infty(M)$ with
$\operatorname{supp}f_j\subset U$ such that $f_j\rightarrow f$ and
$\nabla f_j\rightarrow\nabla f$ uniformly on $\overline U$ as
$j\rightarrow\infty$.
Since $|A_M|$ is bounded on $\overline U$ and
$\mu_F(U)<\infty$, applying \eqref{euclidean} to $f_j$ and letting
$j\rightarrow\infty$ gives
\[
  \int_M |A_M|^2f^2\,d\mu_F
  =\lim_{j\rightarrow\infty}\int_U |A_M|^2f_j^2\,d\mu_F
  \leq\lim_{j\rightarrow\infty}\int_U|\nabla f_j|^2\,d\mu_F
  =\int_M|\nabla f|^2\,d\mu_F.
\]
\end{samepage}

\begin{samepage}
It follows that $F$ is a stable minimal immersion, since $H=0$
on $M$ and \eqref{euclidean} holds for every $f\in C_c^1(M)$.
For $n=2$, the global unit normal $\nu$ orients $M$, so
$F(M)$ is a plane in $\R^3$ by \cite[Corollary~4]{FCS}.
In $\R^4$, $\R^5$, $\R^6$ and $\R^7$, the conclusion that
$F(M)$ is an affine hyperplane follows from
\cite[Theorem~1.1]{CL}, \cite[Theorem~1.1]{CLMS},
\cite[Theorem~1.1]{Mazet} and \cite[Theorem~1.1]{HLW}, respectively.\par
\end{samepage}

\begin{samepage}
Since $\Phi_{\rm E}\in\B_n$ for $2\leq n\leq6$, we may take
$\Phi_0=\Phi_{\rm E}$ in Theorem~\ref{main} and choose
$\varepsilon_n>0$, $C_n>0$ and $\beta_n\in(0,1)$ as in
\textup{(ii)}, all depending only on $n$. For every $\Phi\in\I_n$ with
\[
  d_2(\Phi,\Phi_{\rm E})=\|\Phi-1\|_{C^2(\Sphere^n)}<\varepsilon_n,
\]
\eqref{decay} therefore holds with $C=C_n$ and $\beta=\beta_n$
whenever $(F,\nu)$ is $\Phi$-stable in $B_M(p,R)\Subset M^\circ$.
Moreover, \eqref{bernstein-neighborhood} with $\Phi_0=\Phi_{\rm E}$
and $\varepsilon=\varepsilon_n$ gives $\Phi\in\B_n$.
This completes the proof.
\end{samepage}
\end{proof}

\noindent
\textbf{Conflict of interest.}
On behalf of all authors, the corresponding author states that there is no conflict of interest.

\medskip

\noindent
\textbf{Ethics approval.}
 Not applicable.

\medskip

\noindent
\textbf{Data Availability Statements.}
Data sharing not applicable to this article as no datasets were generated or analysed during the current study.

\medskip

\noindent
\textbf{AI Usage Statement.}

ChatGPT (GPT-6) was used to improve the English and the clarity of the exposition in the preparation of this manuscript. All suggestions were independently reviewed and verified by the authors, who take full responsibility for the content of the paper.

\medskip

\noindent
\textbf{Acknowledgements.}
C. Ji is supported by the National Natural Science Foundation of China
(No.~12571117).

\end{document}